\documentclass[11pt,a4paper,twoside,reqno]{amsart}
\usepackage[T1]{fontenc}
\usepackage{lmodern}
\usepackage[a4paper,inner=30mm,outer=33mm,top=29mm,bottom=30mm,headsep=8mm]{geometry}
\usepackage{amsmath,amssymb,mathtools,bm}
\usepackage[expansion=false]{microtype}
\usepackage[english]{babel}
\usepackage[section]{algorithm}
\usepackage{array,booktabs}

\usepackage[dvipsnames]{xcolor}
\usepackage{tikz}
\usetikzlibrary{arrows.meta,calc}
\definecolor{sea}{HTML}{006D70}
\definecolor{ink}{HTML}{163954}
\definecolor{amber}{HTML}{BA4D00}
\definecolor{plum}{HTML}{792451}
\definecolor{mist}{HTML}{E2F4F1}
\tikzset{arr/.style={-{Stealth[length=4.6pt,width=4pt]},line width=.78pt},
         gridline/.style={draw=sea!80,line width=.42pt},
         lab/.style={font=\footnotesize,inner sep=1.2pt,text=ink}}
\usepackage[colorlinks=true,linkcolor=BrickRed,citecolor=ForestGreen,
 bookmarksopen=true,bookmarksnumbered=true,
 pdftitle={Spherical t-Designs on the Two-Sphere for Every N at Least (4/(pi sqrt(3)) + o(1)) t Squared}]{hyperref}

\theoremstyle{plain}
\newtheorem{theorem}{Theorem}[section]
\newtheorem{lemma}[theorem]{Lemma}
\theoremstyle{definition}
\newtheorem{remark}{Remark}[section]
\numberwithin{equation}{section}

\newcommand{\R}{\mathbb R}
\newcommand{\Z}{\mathbb Z}
\newcommand{\C}{\mathbb C}
\newcommand{\Sph}{\mathbb S^2}
\newcommand{\dd}{\,\mathrm d}
\newcommand{\dist}{\operatorname{dist}}
\newcommand{\FT}[1]{\mathcal{F}\!\left[#1\right]}
\newcommand{\grad}{\nabla}
\newcommand{\layercounts}{%
 q_h^-=\begin{cases}
 q+1,&2h+1\le r_B,\\
 q,&2h+1>r_B,
 \end{cases}
 \qquad
 q_h^+=\begin{cases}
 q+1,&2h+2\le r_B,\\
 q,&2h+2>r_B.
 \end{cases}%
}

\newcommand{\Addresses}{{ \bigskip \footnotesize

Zhiqiang Xu, \textsc{State Key Laboratory of Mathematical Sciences, Academy of Mathematics and Systems Science, Chinese Academy of Sciences, Beijing 100190, China;    School of Mathematical Sciences, University of Chinese Academy of Sciences, Beijing 100049, China. } \par\nopagebreak \textit{E-mail address}: \texttt{xuzq@lsec.cc.ac.cn}

\medskip

Zili Xu, \textsc{School of Mathematical Sciences,  Key Laboratory of MEA (Ministry of Education), Shanghai Key Laboratory of PMMP, and Nantong Institute for Applied Mathematics and Artificial Intelligence, East China Normal University, Shanghai 200241, China}\par\nopagebreak \textit{E-mail address}: \texttt{zlxu@math.ecnu.edu.cn} }}

\newcommand{\eu}[1]{\lVert #1\rVert_{\ell_2}}

\newcommand{\ip}[2]{\langle #1,#2\rangle}
\newcommand{\av}[1]{\int_{\Sph} #1\dd\sigma}
\allowdisplaybreaks[1]
\title[Spherical $t$-designs of prescribed size]{Spherical $t$-Designs on $\Sph$ for Every $N\ge\left(\frac{4}{\pi\sqrt{3}}+o(1)\right)t^2$}
\date{}
\begin{document}
\author{Zhiqiang Xu, Zili Xu}
\begin{abstract}
For any \(c>\frac{4}{\pi\sqrt3}\approx 0.7351\), we prove that for all sufficiently large
integers \(t\) and every integer \(N\ge ct^2\), the unit sphere
in \(\R^3\) admits a spherical \(t\)-design consisting of exactly
\(N\) distinct points. Taking \(c=1\) and
\(N=(t+1)^2\) establishes the  conjecture of Chen, Frommer
and Lang for all sufficiently large \(t\). Our proof refines the
Brouwer degree argument of Bondarenko, Radchenko and Viazovska
by constructing initial point configurations with a substantially
smaller quadrature error.
\end{abstract}

\maketitle
\markboth{ZHIQIANG XU AND ZILI XU}{SPHERICAL \(t\)-DESIGNS OF PRESCRIBED SIZE}

\begingroup
\normalsize
\hypersetup{linkcolor=black}
\tableofcontents
\endgroup
\section{Introduction}\label{sec:introduction}

\subsection{Problem setup}
We write \(\R,\C,\Z\) for the real numbers, complex numbers and integers.
Vectors are columns, \(T\) denotes transpose, and
\(\eu{\bm v}=(\sum_j |v_j|^2)^{1/2}\) for real or complex vectors.
For real vectors we write \(\ip{\bm u}{\bm v}=\sum_j u_jv_j\).
Let \(d,t,N\) be positive integers. Equip the unit sphere
\(\mathbb S^d=\{\bm x\in\R^{d+1}:\eu{\bm x}=1\}\)
with normalized surface measure \(\sigma_d\).
A list \(\bm x_1,\ldots,\bm x_N\in\mathbb S^d\) is a
\emph{spherical \(t\)-design} if
\begin{equation}\label{design}
 \frac1N\sum_{i=1}^N P(\bm x_i)
 =\int_{\mathbb S^d}P(\bm x)\dd\sigma_d(\bm x)
\end{equation}
for every real polynomial in \(d+1\) variables of total degree at most
\(t\).
Delsarte, Goethals and Seidel~\cite{DGS1977} introduced the classical
definition for finite sets.
For integers \(d,t\ge1\), define
\[
 N(d,t)=\min\bigl\{N\ge1:\text{there is a spherical }t\text{-design}
             \text{ in }\mathbb S^d\text{ of size $N$}\bigr\}.
\]
The Fisher-type bound of Delsarte, Goethals, and Seidel~\cite{DGS1977}
 gives
\[
 N(d,t)\ge
 \begin{cases}
 \displaystyle\binom{d+k}{d}+\binom{d+k-1}{d},&t=2k,\\[5pt]
 \displaystyle 2\binom{d+k}{d},&t=2k+1.
 \end{cases}
\]
In particular, for \(d=2\) this yields
\[
 \liminf_{t\to\infty}\frac{N(2,t)}{t^2}\ge\frac14.
\]
Our goal is to give an explicit upper bound for
\[
 \limsup_{t\to\infty}\frac{N(2,t)}{t^2}.
\]

\subsection{Related work}
In this paper we focus on \(\Sph\), write
\(\sigma=\sigma_2\), and let \(\Pi_t\) be the space of restrictions to \(\Sph\)
of real polynomials in three variables of total degree at most \(t\).
Thus \(\dd\sigma=\dd S/(4\pi)\), where \(\dd S\) is ordinary surface area.

Let \(j_{1,1}=3.83170597\ldots\) be the first positive zero of the Bessel
function \(J_1\) of the first kind. On \(\Sph\), Yudin's
bound~\cite[(3)]{Yudin1997} improves the Fisher lower bound to
\[
 \liminf_{t\to\infty}\frac{N(2,t)}{t^2}
 \ge \frac{4}{j_{1,1}^2}=0.27244299\ldots
\]
Gorbachev~\cite[p.~13 and Theorem~1]{Gorbachev2014} gives this asymptotic
form of Yudin's bound and strengthens it to
\[
 \liminf_{t\to\infty}\frac{N(2,t)}{t^2}>0.275.
\]
Both lower bounds apply to lists with repetitions. In the linear
programming argument~\cite[pp.~674--675]{Yudin1997}, coincident nodes
add nonnegative terms to the diagonal contribution in the sum over
pairs of indices. Exactness and positive definiteness give the same
upper bound on this sum for lists as for sets.

Seymour and Zaslavsky~\cite{SeymourZaslavsky1984} proved that, for
fixed degree and dimension, spherical designs exist with every
sufficiently large number of points. Korevaar and Meyers
\cite{KorevaarMeyers1993} obtained the quantitative bound
\(N(2,t)=O(t^3)\) and conjectured the optimal order \(O(t^2)\).
The partition and topological methods of Bondarenko and Viazovska
\cite{BondarenkoViazovska2010} led to further existence bounds.
Bondarenko, Radchenko, and Viazovska~\cite[Theorem~1]{BRV2013} proved the
optimal-order theorem. There is a constant \(C>0\) such that a
spherical \(t\)-design with exactly \(N\) points exists whenever
\(N\ge Ct^2\). Their later work~\cite{BRV2015} additionally provides
well-separated points. Recently, Arman, Bondarenko, Prymak and Radchenko~\cite{ABPR26} constructed
spherical \(5\)-designs on \(\mathbb S^d\) with at most \(72(d+1)^2\) points.

For the two-dimensional sphere, Hardin and
Sloane~\cite{HardinSloane1996} conjectured that
\[
 \limsup_{t\to\infty}\frac{N(2,t)}{t^2}\le \frac12.
\]
Their conjecture is supported by numerical evidence and a
proposed infinite family of spherical \(t\)-designs with
\(N=12m\) points satisfying \(N\sim t^2/2\) as \(t\to\infty\).
See also~\cite[p.~444]{BRV2013}.
Chen and Womersley~\cite{ChenWomersley2006} studied designs of size
\((t+1)^2\) for which evaluation on the nodes determines each member
of \(\Pi_t\) uniquely. Such nodes form a \emph{fundamental system}.
Chen, Frommer and Lang~\cite[pp.~291--292]{ChenFrommerLang2011}
proved the existence of such designs for \(1\le t\le100\) by interval
arithmetic. They conjectured that for every positive integer \(t\)
there is a spherical \(t\)-design with \((t+1)^2\) points and
suggested further that the points can form a fundamental system.

Numerical work on \(\Sph\) also addresses the geometry of the nodes.
An, Chen, Sloan and Womersley~\cite{ACSW2010} maximized a
Gram determinant subject to the design equations and studied the
separation and covering radius of the resulting configurations.
They later used these well-conditioned designs for regularized
least squares approximation~\cite{ACSW2012}.
An and Xiao~\cite{AX2020} used the Barzilai--Borwein method to
minimize a nonnegative functional whose zeros are spherical designs.
Zhuang and coauthors studied nested spherical designs, numerical
methods for constructing spherical designs, and their applications
to function approximation~\cite{AZ2026,JZ2026,XZ2023,XZ2025,XZ2026,ZZ2024}.

On \(\Sph\), Xu and Xu~\cite[Theorem~1.1]{XuXu2026} used a
cubed-sphere partition to prove the existence of spherical \(t\)-designs
with \(6q^2\) points for every integer \(q\ge3t\). Taking \(q=3t\)
gives \(N(2,t)\le54t^2\). Here we seek an explicit bound that covers
every integer \(N\) above a quadratic threshold.

\subsection{Our contribution}
The following theorem is the main result of this paper, which presents a sharper upper bound on $\limsup_{t\to\infty}\frac{N(2,t)}{t^2}$ by refining the
Brouwer degree argument of Bondarenko, Radchenko and Viazovska.  

\begin{theorem}\label{main}
For every real \(c>4/(\pi\sqrt3)\) there is an integer \(T_0(c)\)
such that, for every integer \(t\ge T_0(c)\) and every integer
\(N\ge ct^2\), there is a spherical \(t\)-design on \(\Sph\)
consisting of \(N\) distinct points. In particular,
\begin{equation}\label{eq:main-asymptotic}
 \limsup_{t\to\infty}\frac{N(2,t)}{t^2}\le\frac{4}{\pi\sqrt3}\approx 0.7351.
\end{equation}
\end{theorem}

\begin{remark}
Taking \(c=1\) and \(N=(t+1)^2\)
proves the cardinality conjecture of Chen, Frommer and Lang
\cite{ChenFrommerLang2011} for \(t\ge T_0(1)\).
Combining Gorbachev's lower bound~\cite[Theorem~1]{Gorbachev2014}
with \eqref{eq:main-asymptotic} gives
\[
 0.275
 < \liminf_{t\to\infty}\frac{N(2,t)}{t^2}
 \le \limsup_{t\to\infty}\frac{N(2,t)}{t^2}
 \le \frac{4}{\pi\sqrt3}\approx 0.7351.
\]
A refinement of the method developed in this paper allows us to
reduce the constant \({4}/({\pi\sqrt3})\) in Theorem~\ref{main} to
\(\sqrt{15}/(2\pi)\approx 0.6164\).
We retain the constant \({4}/({\pi\sqrt3})\) to keep the presentation concise and to highlight the main ideas of the proof.
Our upper bound still exceeds the conjectured coefficient \(1/2\)
of Hardin and Sloane~\cite{HardinSloane1996}. 
%
%
\end{remark}

\subsection{Proof strategy}
Fix \(c>4/(\pi\sqrt3)\). Following Bondarenko, Radchenko and
Viazovska (BRV)~\cite{BRV2013}, we choose initial points \(\bm x_i\)
independent of the polynomial \(P\), then move them continuously as
functions of \(P\). For mean-zero \(P\)
with \(\int_{\Sph}\eu{\grad P}\dd\sigma=1\), where \(\grad P\) is
the spherical gradient, we need the final sample mean to be positive.

The key estimate is Lemma~\ref{all}, \eqref{small}. Before any point
moves, for all sufficiently large \(t\) and \(N\ge ct^2\) we have
\[
 \sup_{\substack{P\in\Pi_t\\ \int_{\Sph}\eu{\grad P}\dd\sigma=1}}
 \sqrt N\left|\frac1N\sum_{i=1}^N P(\bm x_i)-\av P\right|
 \le CN^{-1/48}=o(1).
\]
To obtain this uniform decay we write \(P=(P-Q)+Q\), with \(Q\)
a smooth local average. Lemma~\ref{difference} estimates the first
part by comparison with planar rows. For \(Q\), the choice of the
number of points in each block cancels the leading error from their
positions, as proved in Lemma~\ref{smooth}. Section~\ref{sec:combine}
combines the bounds \eqref{high} and \eqref{low}.

The initial error bound on \(\Sph\) in
\cite[Section~4, (8) and (12)]{BRV2013} is proportional
to the largest cell diameter, bounded there by a constant times \(N^{-1/2}\).
The estimate for the initial centers in the \(54t^2\) construction
of Xu and Xu~\cite[(4.14), (4.26) and (5.6a)]{XuXu2026} is \(O(1/t)\) at
\(N=54t^2\). After multiplication by \(\sqrt N\), these estimates
give a bound independent of \(N\) in their respective ranges. They do not imply the
uniform decay above for the initial points.

This decay is crucial because \eqref{lower} and \eqref{osc}
give a gain of at least \(a\lambda/(8\sqrt N)\) in the sample mean,
where \(a>0\) is the lower sampling constant in \eqref{lower} and \(\lambda>0\) is
the fixed step factor chosen in Section~\ref{sec:move}. We need only
\(CN^{-1/48}<a\lambda/8\), which holds eventually for any such
constants. The remaining restriction on \(c\) comes from a single
frequency bound used in both the gradient and integration estimates,
as explained in Remark~\ref{rem:bandwidth}.

\section{Notation and the Brouwer degree argument}\label{reduction}
\subsection{Polynomials on the sphere}
Unless otherwise specified, \(c>4/(\pi\sqrt3)\) is fixed.
A positive constant \(C\) may change from line to line and may
depend on \(c\), but is independent of \(N,t,P\).
We write \(O(b)\) for a scalar or vector of length at most \(Cb\)
and \(a\sim b\) when \(a/b\) tends to one in the indicated limit.
A subscript can indicate dependence on a fixed parameter.
We use \(\lfloor s\rfloor,\lceil s\rceil\) for the floor and ceiling of \(s\).

Write \(\dist(\bm x,\bm y)=\arccos\ip{\bm x}{\bm y}\) on the sphere.
The open ball \(B(\bm x,r)\) uses this distance on the sphere and
Euclidean distance in the plane. Polar integration gives
\(\sigma(B(\bm x,r))=\sin^2(r/2)\) for \(0\le r\le\pi\).
Using \(2s/\pi\le\sin s\le s\) on \([0,\pi/2]\) gives
\begin{equation}\label{cap}
 r^2/\pi^2\le \sigma(B(\bm x,r))\le r^2/4
 \qquad \forall\,r\in[0,\pi].
\end{equation}
The upper bound remains valid for larger radii. Write \(\bm I_m\) for
the identity matrix of size \(m\) and \(\bm e_j\) for a coordinate
unit vector. Let \(\grad_{\R^m}\) denote the column of ordinary
partial derivatives on \(\R^m\). For a smooth extension \(\widetilde P\) of \(P\) set
\[
 \grad P(\bm x)=(\bm I_3-\bm x\bm x^T)\grad_{\R^3}\widetilde P(\bm x),
 \qquad \|P\|=\av{\eu{\grad P}} .
\]
The projection gives the unique tangent vector representing the
directional derivatives along the sphere, independently of the
extension. Its components have degree at most \(t+1\) if \(P\in\Pi_t\).
On \(\Pi_t^0=\{P\in\Pi_t:\av{P}=0\}\) this seminorm is a norm, since a
function with zero gradient is constant along every great circle.

\subsection{The BRV criterion}
Following BRV~\cite[Theorem~A, p.~445, and Section~2]{BRV2013},
we use the inner product
\[
 \langle P,H\rangle_*=\av{PH},
 \qquad \forall\ P,H\in\Pi_t^0,
\]
and define the  open set
\[
 \Omega=\{P\in\Pi_t^0:\|P\|<1\}.
\]
We write \(\overline\Omega=\{P\in\Pi_t^0:\|P\|\le1\}\) for its closure
and \(\partial\Omega=\{P\in\Pi_t^0:\|P\|=1\}\) for its boundary.
Let \(m=\dim\Pi_t^0\) and let \(Q_1,\ldots,Q_m\) be an orthonormal
basis for this inner product. For \(\bm x\in\Sph\) define
\[
 G_{\bm x}=\sum_{j=1}^m Q_j(\bm x)Q_j .
\]
Expanding \(P\in\Pi_t^0\) in this basis gives
\(\langle G_{\bm x},P\rangle_*=P(\bm x)\).
For any positive integer \(N\) and any  \(\bm z_1,\ldots,\bm z_N\in\Sph\),
the design condition
\eqref{design} is therefore equivalent to
\begin{equation}\label{equiv}
 \frac1N\sum_{i=1}^N G_{\bm z_i}=0\quad\text{in }\Pi_t^0 .
\end{equation}
Indeed, pairing with every \(P\in\Pi_t^0\) gives precisely the
zero-mean conditions, and the constant part of each polynomial
integrates exactly.

For this norm ball, Brouwer's fixed point theorem gives a direct
proof of the boundary criterion used in the degree argument.
\begin{lemma}\label{degree}
For integers \(t,N\ge1\), let \(\bm z_i:\overline\Omega\longrightarrow\Sph\) be continuous for
\(1\le i\le N\). If
\[
 \frac1N\sum_{i=1}^N P(\bm z_i(P))>0
 \qquad\forall\,P\in\Pi_t^0\ \text{with }\|P\|=1 ,
\]
then for some \(P\in\Omega\) the list \((\bm z_i(P))_{i=1}^N\)
is a spherical \(t\)-design.
\end{lemma}
\begin{proof}
Define \(f(P)=N^{-1}\sum_{i=1}^N G_{\bm z_i(P)}\). Its coefficients
in the basis \(Q_1,\ldots,Q_m\) are continuous. On the boundary,
\[
 \langle f(P),P\rangle_*=\frac1N\sum_{i=1}^N P(\bm z_i(P))>0 .
\]
Suppose \(f\) has no zero in \(\overline\Omega\). Then
\(P\mapsto -f(P)/\|f(P)\|\) is continuous and takes this closed
ball into its boundary. The ball is convex and compact, since the
space is finite dimensional. Brouwer's fixed point theorem gives
a point \(P\) with \(P=-f(P)/\|f(P)\|\). In particular \(\|P\|=1\),
but
\[
 \langle f(P),P\rangle_*=-\|f(P)\|\int_{\Sph}P^2\dd\sigma<0 ,
\]
a contradiction. Thus \(f\) has a zero, and the strict boundary
inequality puts it in \(\Omega\). Now apply \eqref{equiv}.
\end{proof}

\section{Proof of Theorem~\ref{main}}\label{construct}
\subsection{Construction of the initial points}\label{placements}

Fix a sufficiently large integer \(N\). Algorithm~\ref{alg:patch}
returns \(N\) initial nodes. We first give the formulas used in its
four steps. In particular, all planar positions on one patch are
measured in the same square \([0,1]^2\).

\par
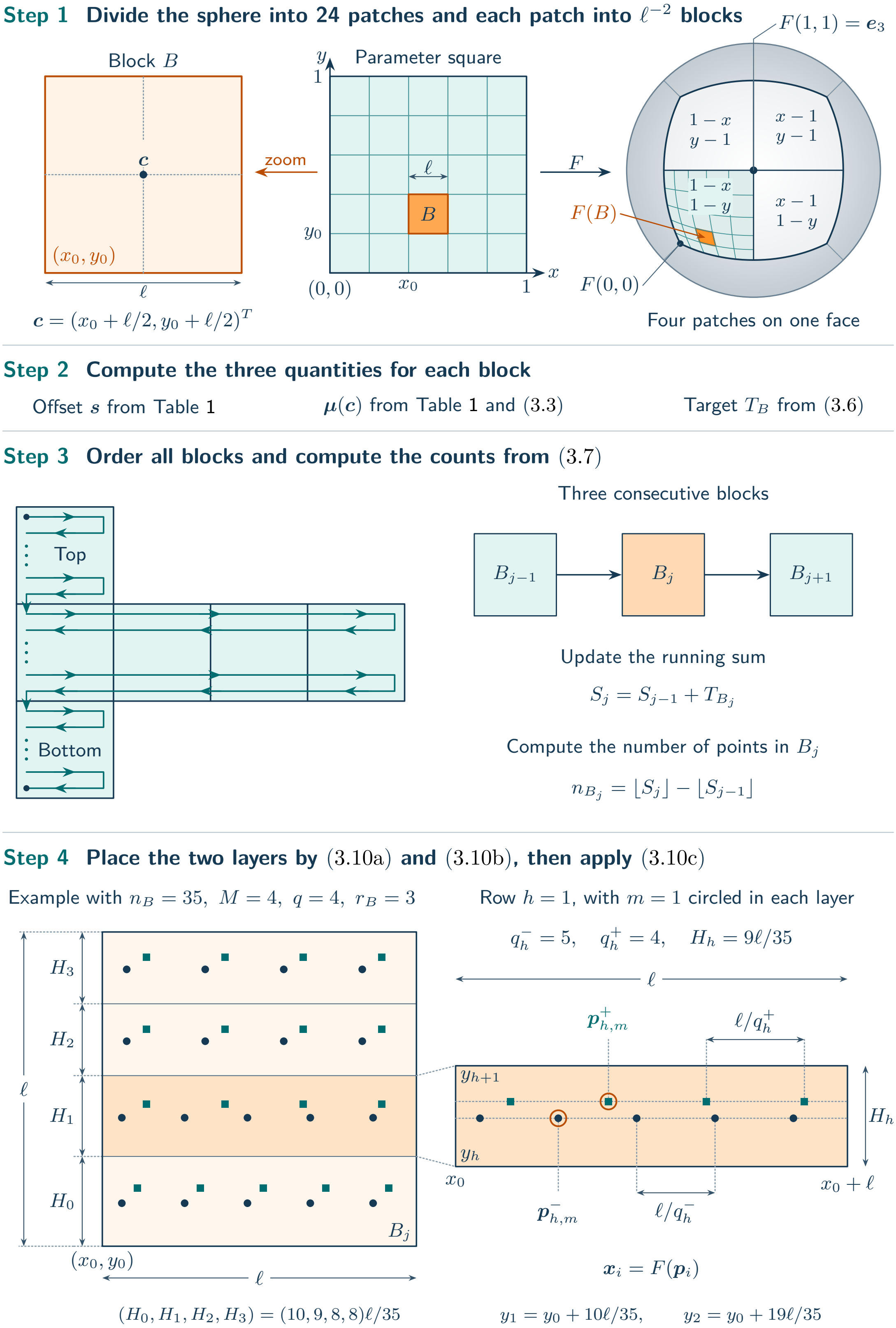
\begin{figure}[p]
\centering
\hypersetup{allcolors=black}
\begin{tikzpicture}[
  x=1cm,y=1cm,line cap=round,line join=round,
  every node/.style={font=\sffamily\footnotesize,text=ink,inner sep=1pt},
  detail/.style={font=\sffamily\scriptsize},
  rule/.style={ink!28,line width=.45pt},
  loweredge/.style={draw=ink!78,line width=.54pt},
  upperedge/.style={draw=sea,line width=.65pt,dash pattern=on 2.2pt off 1.4pt},
  outline/.style={draw=ink,line width=.68pt},
  guide/.style={draw=ink!50,densely dotted,line width=.55pt},
  dim/.style={ink!87,line width=.42pt,{Stealth[length=1.25mm]}-{Stealth[length=1.25mm]}},
  flow/.style={-Stealth,ink,line width=.65pt},
  declare function={
    fx(\x,\y)=(\x-1)/sqrt(1+(1-\x)^2+(1-\y)^2);
    fy(\x,\y)=(\y-1)/sqrt(1+(1-\x)^2+(1-\y)^2);}]
\newcommand{\steptitle}[4]{%
 \node[anchor=west,inner sep=0pt,font=\sffamily\bfseries\small] at (#1,#2)
 {\textcolor{sea}{Step #3}\hspace{.7em}#4};}
\newcommand{\loPt}[2]{\node[circle,inner sep=0pt,minimum size=3.5pt,fill=ink] at (#1,#2) {};}
\newcommand{\hiPt}[2]{\node[inner sep=0pt,minimum size=3.35pt,fill=sea] at (#1,#2) {};}
\steptitle{0}{21.32}{1}{Divide the sphere into 24 patches and each patch into \(\ell^{-2}\) blocks}
\begin{scope}[shift={(.68,17.18)},x=3.16cm,y=3.16cm]
 \filldraw[draw=amber,fill=orange!10,line width=.83pt] (0,0) rectangle (1,1);
 \draw[guide] (.5,0)--(.5,.54) (.5,.68)--(.5,1) (0,.5)--(1,.5);
 \loPt{.5}{.5}
 \node[above=3pt,fill=orange!10] at (.5,.5) {\(\bm c\)};
 \node[above right=2pt,text=amber] at (0,0) {\((x_0,y_0)\)};
 \draw[dim] (.002,-.05)--(.998,-.05) node[midway,below,detail] {\(\ell\)};
 \node[above=3pt] at (.5,1) {Block \(B\)};
\end{scope}
\node at (2.26,16.42) {\(\bm c=(x_0+\ell/2,y_0+\ell/2)^T\)};
\begin{scope}[shift={(5.26,17.18)},x=3.16cm,y=3.16cm]
 \fill[mist] (0,0) rectangle (1,1);
 \fill[orange!68] (.4,.2) rectangle (.6,.4);
 \foreach \j in {1,2,3,4}
   \draw[sea!70,line width=.45pt] ({\j/5},0)--({\j/5},1) (0,{\j/5})--(1,{\j/5});
 \draw[outline] (0,0) rectangle (1,1);
 \draw[amber,line width=.78pt] (.4,.2) rectangle (.6,.4);
 \node at (.5,.3) {\(B\)};
 \draw[dim] (.4,.49)--(.6,.49) node[midway,above] {\(\ell\)};
 \draw[flow] (0,0)--(1.095,0) node[right] {\(x\)};
 \draw[flow] (0,0)--(0,1.095) node[left] {\(y\)};
 \node[below=2pt] at (0,0) {\((0,0)\)};
 \node[below=2pt] at (.4,0) {\(x_0\)};
 \node[below=2pt] at (1,0) {\(1\)};
 \node[left=2pt] at (0,1) {\(1\)};
 \node[left=2pt] at (0,.2) {\(y_0\)};
 \node[above=3pt] at (.5,1) {Parameter square};
\end{scope}
\draw[flow,amber] (5.05,18.80)--(4.05,18.80) node[midway,above=2pt,detail,text=amber] {zoom};
\draw[flow] (8.65,18.80)--(9.78,18.80) node[midway,above] {\(F\)};
\begin{scope}[shift={(12.07,18.83)},scale=2.04]
 \shade[inner color=white,outer color=ink!26] (0,0) circle (1);
 \foreach \angle in {45,135,225,315}
   \draw[ink!52,line width=.46pt] (\angle:{sqrt(2/3)})--(\angle:1);
 \draw[ink!63,line width=.6pt] (0,0) circle (1);
 \newcommand{\faceoutline}{%
   plot[domain=-1:1,samples=33] ({\x/sqrt(2+\x*\x)},{-1/sqrt(2+\x*\x)})
   -- plot[domain=-1:1,samples=33] ({1/sqrt(2+\x*\x)},{\x/sqrt(2+\x*\x)})
   -- plot[domain=1:-1,samples=33] ({\x/sqrt(2+\x*\x)},{1/sqrt(2+\x*\x)})
   -- plot[domain=1:-1,samples=33] ({-1/sqrt(2+\x*\x)},{\x/sqrt(2+\x*\x)}) --cycle}
 \shade[inner color=white,outer color=ink!7] \faceoutline;
 \fill[sea!13]
   plot[domain=0:1,samples=25] ({fx(\x,0)},{fy(\x,0)})
   -- (0,0) -- plot[domain=1:0,samples=25] ({fx(0,\x)},{fy(0,\x)}) --cycle;
 \filldraw[draw=amber,fill=orange!85,line width=.58pt]
   plot[domain=.4:.6,samples=13] ({fx(\x,.2)},{fy(\x,.2)})
   -- plot[domain=.2:.4,samples=13] ({fx(.6,\x)},{fy(.6,\x)})
   -- plot[domain=.6:.4,samples=13] ({fx(\x,.4)},{fy(\x,.4)})
   -- plot[domain=.4:.2,samples=13] ({fx(.4,\x)},{fy(.4,\x)}) --cycle;
 \foreach \k in {.2,.4,.6,.8}{
   \draw[sea!75,line width=.35pt] plot[domain=0:1,samples=21] ({fx(\k,\x)},{fy(\k,\x)});
   \draw[sea!75,line width=.35pt] plot[domain=0:1,samples=21] ({fx(\x,\k)},{fy(\x,\k)});}
 \draw[ink,line width=.56pt] ({-1/sqrt(2)},0)--({1/sqrt(2)},0)
                              (0,{-1/sqrt(2)})--(0,{1/sqrt(2)});
 \draw[ink,line width=.75pt] \faceoutline;
 \loPt{0}{0}
 \coordinate (Fvertex) at ({fx(0,0)},{fy(0,0)});
 \coordinate (FB) at ({fx(.5,.3)},{fy(.5,.3)});
 \node[fill=ink,circle,inner sep=0pt,minimum size=3pt] at (Fvertex) {};
 \node[detail,align=center] at (-.34,.31) {\(1-x\)\\[-1pt]\(y-1\)};
 \node[detail,align=center] at (.34,.34) {\(x-1\)\\[-1pt]\(y-1\)};
 \node[detail,fill=mist,inner sep=.45pt,align=center] at (-.34,-.205) {\(1-x\)\\[-1pt]\(1-y\)};
 \node[detail,align=center] at (.34,-.33) {\(x-1\)\\[-1pt]\(1-y\)};
\end{scope}
\draw[ink!75,thin] (12.07,18.83)--(12.07,20.94)--(12.43,21.18)
 node[right] {\(F(1,1)=\bm e_3\)};
\draw[ink!80,thin] (Fvertex)--(10.29,16.98) node[left] {\(F(0,0)\)};
\draw[amber,line width=.55pt,-{Stealth[length=1.4mm]}] (9.93,18.13)
 node[left,text=amber] {\(F(B)\)}--(FB);
\node at (12.07,16.40) {Four patches on one face};
\draw[rule] (0,16.02)--(14.32,16.02);
\steptitle{0}{15.60}{2}{Compute the three quantities for each block}
\node at (1.95,15.04) {Offset \(\bm s\) from Table~\ref{tab:patches}};
\node at (7.09,15.04) {\(\bm\mu(\bm c)\) from Table~\ref{tab:patches} and \eqref{mu}};
\node at (12.4,15.04) {Target \(T_B\) from \eqref{target}};
\draw[rule] (0,14.64)--(14.32,14.64);
\steptitle{0}{14.21}{3}{Order all blocks and compute the counts from \eqref{allocation}}
\begin{scope}[shift={(.22,8.74)}]
 \foreach \col/\band in {0/2,0/1,1/1,2/1,3/1,0/0}{
    \filldraw[fill=mist,outline] ({1.56*\col},{1.56*\band})
      rectangle ++(1.56,1.56);}
 \foreach \base/\rightedge in {3.12/1.40,1.56/6.08,0/1.40}{
   \begin{scope}[shift={(0,\base)}]
    \foreach \level in {1.40,.42}{
      \draw[sea,line width=.7pt] (.16,\level)--(\rightedge,\level)
            --(\rightedge,{\level-.26})--(.16,{\level-.26});
      \draw[flow,sea] ({.5*\rightedge-.10},\level)--({.5*\rightedge+.25},\level);
      \draw[flow,sea] ({.5*\rightedge+.25},{\level-.26})--({.5*\rightedge-.10},{\level-.26});}
    \foreach \ypos in {.63,.78,.93}
      \fill[sea] (.16,\ypos) circle[radius=.72pt];
   \end{scope}}
 \foreach \ypos in {1.98,2.96}{
   \foreach \xpos in {.78,5.46}{
     \draw[flow,sea] ({\xpos-.20},\ypos)--({\xpos+.20},\ypos);
     \draw[flow,sea] ({\xpos+.20},{\ypos-.26})--({\xpos-.20},{\ypos-.26});}}
 \fill[ink] (.16,4.52) circle[radius=1.4pt];
 \fill[ink] (.16,.16) circle[radius=1.4pt];
 \draw[flow,sea] (.16,3.28)--(.16,2.96);
 \draw[flow,sea] (.16,1.72)--(.16,1.40);
 \node at (.86,3.90) {Top};
 \node at (.86,.78) {Bottom};
\end{scope}
\begin{scope}[shift={(10.62,11.86)},block/.style={draw=ink,line width=.55pt,
 minimum width=1.32cm,minimum height=1.32cm,fill=mist}]
 \node at (0,1.79) {Three consecutive blocks};
 \node[block] (prevblock) at (-2.38,.47) {\(B_{j-1}\)};
 \node[block,fill=orange!30] (currentblock) at (0,.47) {\(B_j\)};
 \node[block] (nextblock) at (2.38,.47) {\(B_{j+1}\)};
 \draw[flow] (prevblock)--(currentblock);
 \draw[flow] (currentblock)--(nextblock);
 \node at (0,-.87) {Update the running sum};
 \node at (0,-1.50) {\(S_j=S_{j-1}+T_{B_j}\)};
 \node at (0,-2.32) {Compute the number of points in \(B_j\)};
 \node at (0,-2.98) {\(n_{B_j}=\lfloor S_j\rfloor-\lfloor S_{j-1}\rfloor\)};
\end{scope}
\draw[rule] (0,8.19)--(14.32,8.19);
\steptitle{0}{7.76}{4}{Place the two layers by \eqref{row:lower} and \eqref{row:upper}, then apply \eqref{row:node}}
\node at (3.36,7.12) {Example with \(n_B=35,\ M=4,\ q=4,\ r_B=3\)};
\node at (10.68,7.12) {Row \(h=1\), with \(m=1\) circled in each layer};
\begin{scope}[shift={(1.60,1.54)},x=5.05cm,y=5.05cm]
 \fill[orange!7] (0,0) rectangle (1,1);
 \fill[orange!22] (0,{10/35}) rectangle (1,{19/35});
 \foreach \h/\nl/\nu/\z/\t in {0/5/5/0/10,1/5/4/10/9,2/4/4/19/8,3/4/4/27/8}{
   \draw[ink!72,thin] (0,{\z/35})--(1,{\z/35});
   \draw[guide] (0,{\z/35})--(-.092,{\z/35});
   \draw[dim] (-.064,{\z/35})--(-.064,{(\z+\t)/35}) node[midway,left=2pt] {\(H_{\h}\)};
   \foreach \j in {1,...,\nl} {\loPt{{(\j-1+149/480)/\nl}}{{(\z+\t*23/48)/35}}}
   \foreach \j in {1,...,\nu} {\hiPt{{(\j-1+269/480)/\nu}}{{(\z+\t*31/48)/35}}}}
 \draw[guide] (0,1)--(-.265,1) (-.092,0)--(-.265,0);
 \draw[dim] (-.250,0)--(-.250,1)
   node[midway,fill=white,inner ysep=3pt] {\(\ell\)};
 \draw[outline] (0,0) rectangle (1,1);
 \node[below=1pt] at (0,0) {\((x_0,y_0)\)};
 \node[above left=1pt] at (1,0) {\(B_j\)};
 \draw[dim] (0,-.101)--(1,-.101) node[midway,fill=white,inner xsep=3pt] {\(\ell\)};
 \coordinate (bot) at (1,{10/35});
 \coordinate (top) at (1,{19/35});
\end{scope}
\begin{scope}[shift={(7.28,2.82)},x=6.30cm,y=1.62cm]
 \coordinate (zoomBottom) at (0,0);
 \coordinate (zoomTop) at (0,1);
 \filldraw[fill=orange!22,outline] (0,0) rectangle (1,1);
 \draw[dim] (1.046,0)--(1.046,1) node[midway,right] {\(H_h\)};
 \node[below right=1pt] at (0,1) {\(y_{h+1}\)};
 \node[above right=1pt] at (0,0) {\(y_h\)};
 \node[below=3pt] at (0,0) {\(x_0\)};
 \node[below=3pt] at (1,0) {\(x_0+\ell\)};
 \draw[guide] (0,{23/48})--(1,{23/48});
 \draw[guide] (0,{31/48})--(1,{31/48});
 \foreach \j in {2,3}{
   \draw[guide] ({(\j+149/480)/5},{23/48})--({(\j+149/480)/5},-.26);
   \draw[guide] ({(\j+269/480)/4},{31/48})--({(\j+269/480)/4},1.26);}
 \draw[dim] ({(2+149/480)/5},-.26)--({(3+149/480)/5},-.26) node[midway,below=2pt] {\(\ell/q_h^-\)};
 \draw[dim] ({(2+269/480)/4},1.26)--({(3+269/480)/4},1.26) node[midway,above=2pt] {\(\ell/q_h^+\)};
 \draw[guide] ({(1+269/480)/4},{31/48})--({(1+269/480)/4},1.26)
    node[above=2pt,text=sea] {\(\bm p_{h,m}^+\)};
 \draw[guide] ({(1+149/480)/5},{23/48})--({(1+149/480)/5},-.26)
    node[below=2pt] {\(\bm p_{h,m}^-\)};
 \foreach \j in {0,1,2,3,4} {\loPt{{(\j+149/480)/5}}{{23/48}}}
 \foreach \j in {0,1,2,3} {\hiPt{{(\j+269/480)/4}}{{31/48}}}
 \draw[amber,line width=.78pt] ({(1+149/480)/5},{23/48}) circle[radius=3.65pt];
 \draw[amber,line width=.78pt] ({(1+269/480)/4},{31/48}) circle[radius=3.65pt];
 \draw[dim] (0,1.86)--(1,1.86) node[midway,fill=white,inner xsep=3pt] {\(\ell\)};
\end{scope}
\draw[guide] (bot)--(zoomBottom) (top)--(zoomTop);
\node at (10.43,6.49) {\(q_h^-=5,\quad q_h^+=4,\quad H_h=9\ell/35\)};
\node at (10.43,1.17) {\(\bm x_i=F(\bm p_i)\)};
\node[detail] at (4.125,.43) {\((H_0,H_1,H_2,H_3)=(10,9,8,8)\ell/35\)};
\node[detail] at (10.58,.43) {\(y_1=y_0+10\ell/35,\qquad y_2=y_0+19\ell/35\)};
\end{tikzpicture}
\caption{Algorithm~\ref{alg:patch}. The dots in Step~3 stand for intermediate lines.
The counts in Step~4 are illustrative. Its fractions use
\(\bm c=(1/2,3/10)^T\) from Step~1.
The circled points have indices \(\lfloor S_{j-1}\rfloor+12\)
and \(\lfloor S_{j-1}\rfloor+17\) in \eqref{row:node}.}\label{fig:steps}
\end{figure}

\medskip\noindent\textbf{Step 1. Divide the sphere into patches and blocks.}\quad
Cut each face of the cube \([-1,1]^3\) into four unit squares through
the face center. Their radial projections form \(24\) congruent spherical
patches, each of normalized area \(1/24\). On each parameter square
measure \(x\) to the right and \(y\) upwards from \((0,0)\).
For the shaded patch in Figure~\ref{fig:steps} the map is
\begin{equation}\label{map}
 F(x,y)=\frac{(1-x,1-y,1)^T}{\sqrt{1+(1-x)^2+(1-y)^2}},
 \qquad\forall\,(x,y)\in[0,1]^2 .
\end{equation}
Its image is
\(\{\bm z\in\Sph:0\le z_1\le z_3,\ 0\le z_2\le z_3\}\),
since the inverse is \((1-z_1/z_3,1-z_2/z_3)\).
The drawing uses \((-z_1,-z_2)\) as screen coordinates.
For the other patches use the numerators in Table~\ref{tab:patches}
with the same denominator. In all cases \(F(0,0)\) is a projected
cube vertex and \(F(1,1)\) is a face center. Write \(F(\bm p)=F(x,y)\)
for \(\bm p=(x,y)^T\).

Divide each axis into \(\lceil N^{1/3}\rceil\) equal intervals.
This gives \(\ell^{-2}\) square blocks per patch, each of side
\(\ell\). For \(B=[x_0,x_0+\ell]\times[y_0,y_0+\ell]\), let
\(\bm c\) denote its center. Thus
\begin{equation}\label{gridcell}
 \ell=\frac1{\lceil N^{1/3}\rceil},\qquad
 x_0,y_0\in\{0,\ell,\ldots,1-\ell\},\qquad
 \bm c=(x_0+\ell/2,y_0+\ell/2)^T.
\end{equation}
In particular, \(\ell=N^{-1/3}\) for perfect cubes and
\(\ell\sim N^{-1/3}\) in general. We distinguish blocks on
different patches even when their parameter coordinates coincide.
The spherical image of \(B\) is \(F(B)\).

\par\medskip\noindent\textbf{Step 2. Compute the offset, the position fractions and the target.}\quad
Each row of Table~\ref{tab:patches} gives one patch, identified by the cube
point in the first column. Read the five pairs as column vectors.
All blocks on that patch use the same \(\bm s\) and the same function
\(\bm\mu\), evaluated at their respective centers for placement.
\begin{enumerate}
\item Divide the second entry by \(24\) to get the offset \(\bm s=(s_1,s_2)^T\).
\item Divide the remaining four entries by \(24\) to get the values
of \(\bm\mu=(\mu_1,\mu_2)^T\) at the four corners of this patch.
\end{enumerate}
\begin{table}[!t]
\caption{The map, offset and corner values for each patch.}\label{tab:patches}
\centering
\small
\setlength{\tabcolsep}{5.4pt}
\renewcommand{\arraystretch}{1.08}
\begin{tabular}{@{}>{$}l<{$}@{\quad}>{$}c<{$}@{\quad}*{4}{>{$}c<{$}}@{}}
\toprule
 \text{Patch} &\text{Offset}&
 \multicolumn{4}{c}{Values of \(24\bm\mu\) at the four corners}\\
 \cmidrule(lr){1-1}\cmidrule(lr){2-2}\cmidrule(lr){3-6}
 \text{Numerator of }F & 24\bm s & (0,0) & (1,0) & (0,1) & (1,1)\\
\midrule
 (1,1-x,1-y)^T & (1,3) & (8,16) & (13,9) & (11,15) & (11,15)\\
 (1,1-x,y-1)^T & (1,3) & (8,16) & (13,9) & (13,9) & (13,9)\\
 (1,x-1,1-y)^T & (1,3) & (8,16) & (11,15) & (11,15) & (13,9)\\
 (1,x-1,y-1)^T & (1,3) & (8,16) & (11,15) & (13,9) & (11,15)\\
\addlinespace[3pt]
 (-1,1-x,1-y)^T & (1,3) & (8,16) & (13,9) & (11,15) & (11,15)\\
 (-1,1-x,y-1)^T & (1,3) & (8,16) & (13,9) & (13,9) & (13,9)\\
 (-1,x-1,1-y)^T & (1,3) & (8,16) & (11,15) & (11,15) & (13,9)\\
 (-1,x-1,y-1)^T & (1,3) & (8,16) & (11,15) & (13,9) & (11,15)\\
\addlinespace[3pt]
 (1-x,1,1-y)^T & (-1,2) & (16,8) & (11,10) & (13,14) & (13,14)\\
 (1-x,1,y-1)^T & (-1,2) & (16,8) & (11,10) & (11,10) & (11,10)\\
 (x-1,1,1-y)^T & (-1,2) & (16,8) & (13,14) & (13,14) & (11,10)\\
 (x-1,1,y-1)^T & (-1,2) & (16,8) & (13,14) & (11,10) & (13,14)\\
\addlinespace[3pt]
 (1-x,-1,1-y)^T & (-1,2) & (16,8) & (11,10) & (13,14) & (13,14)\\
 (1-x,-1,y-1)^T & (-1,2) & (16,8) & (11,10) & (11,10) & (11,10)\\
 (x-1,-1,1-y)^T & (-1,2) & (16,8) & (13,14) & (13,14) & (11,10)\\
 (x-1,-1,y-1)^T & (-1,2) & (16,8) & (13,14) & (11,10) & (13,14)\\
\addlinespace[3pt]
 (1-x,1-y,1)^T & (3,2) & (8,16) & (9,14) & (15,10) & (15,10)\\
 (1-x,y-1,1)^T & (3,2) & (8,16) & (9,14) & (9,14) & (9,14)\\
 (x-1,1-y,1)^T & (3,2) & (8,16) & (15,10) & (15,10) & (9,14)\\
 (x-1,y-1,1)^T & (3,2) & (8,16) & (15,10) & (9,14) & (15,10)\\
\addlinespace[3pt]
 (1-x,1-y,-1)^T & (3,2) & (8,16) & (9,14) & (15,10) & (15,10)\\
 (1-x,y-1,-1)^T & (3,2) & (8,16) & (9,14) & (9,14) & (9,14)\\
 (x-1,1-y,-1)^T & (3,2) & (8,16) & (15,10) & (15,10) & (9,14)\\
 (x-1,y-1,-1)^T & (3,2) & (8,16) & (15,10) & (9,14) & (15,10)\\
\bottomrule
\end{tabular}
\end{table}
For each patch form the function \(\bm\mu\) by bilinear interpolation.
For each block on that patch substitute \(x=x_0+\ell/2\) and
\(y=y_0+\ell/2\) into this formula to obtain \(\bm\mu(\bm c)\).
\begin{equation}\label{mu}
 \bm\mu(x,y)=(1-x)(1-y)\bm\mu(0,0)+x(1-y)\bm\mu(1,0)+(1-x)y\bm\mu(0,1)+xy\bm\mu(1,1).
\end{equation}
Each horizontal row of sampling points in \(B\) has two layers.
All its rows use the same fractions
\begin{equation}\label{frac}
 \underbrace{\bm\mu(\bm c)-\bm s}_{\text{lower layer}},
 \qquad
 \underbrace{\bm\mu(\bm c)+\bm s}_{\text{upper layer}} .
\end{equation}
The first component gives the distance of the leftmost point from the
left edge of \(B\), in units of the layer spacing. The second gives the
height above the bottom of the row as a fraction of its height.
The four coefficients in \eqref{mu} are nonnegative and sum to one.
Thus \(8/24\le\mu_j\le16/24\), and \(|s_j|\le3/24\) for \(j=1,2\).
All fractions lie in \([5/24,19/24]\), with \(s_2>0\).
\begin{enumerate}
\setcounter{enumi}{2}
\item Compute the real target \(T_B\). Use the following function
on all \(24\) patches.
\end{enumerate}
\begin{equation}\label{rho}
 \rho(x,y)=\frac{1}{\sqrt{8\pi}}
 \left(\frac{1+(1-x)^2}
 {(1+(1-y)^2)\,[1+(1-x)^2+(1-y)^2]^3}\right)^{1/4}.
\end{equation}
The desired numbers of rows per unit height and of points per
unit length in each layer are \(\sqrt N\,\rho(x,y)\) and
\(\sqrt N\,\rho(y,x)\), respectively. The target count is
\begin{equation}\label{target}
 T_B=N\sigma(F(B))+2\sqrt N\int_B
 \Big\{\partial_x\big[(\mu_1-\tfrac12)\rho(x,y)\big]
 +\partial_y\big[(\mu_2-\tfrac12)\rho(y,x)\big]\Big\}\dd x\dd y .
\end{equation}
Here \(\mu_1=\mu_1(x,y)\) and \(\mu_2=\mu_2(x,y)\) are the first and second
components of \(\bm\mu(x,y)\) in \eqref{mu}. 
The derivatives in \eqref{target} act on the full products, including the factors that contain \(\mu_j(x,y)\).
For the first term use
\(\sigma(F(B))=(4\pi)^{-1}\int_B[1+(1-x)^2+(1-y)^2]^{-3/2}\dd x\dd y\).
For the derivative terms take the right minus left boundary values
and integrate in \(y\), then the top minus bottom values and integrate
in \(x\). These terms account for the mean position of the two layers.
Only the placement formula uses the fixed block value \(\bm\mu(\bm c)\).

\begin{algorithm}[!t]
\caption{Construct the \(N\) initial nodes \(\bm x_1,\ldots,\bm x_N\in\mathbb{S}^2\)}\label{alg:patch}
\small\raggedright
\setlength{\parindent}{0pt}
\setlength{\parskip}{1.15pt}
\textbf{Input}\quad A sufficiently large integer \(N\).\par
\textbf{Output}\quad An ordered list \(\bm x_1,\ldots,\bm x_N\in\Sph\).\par
\medskip
\textbf{Step 1. Divide the sphere into patches and blocks.}\par
Project the four unit squares on each cube face radially onto \(\Sph\).
Set \(\ell=1/\lceil N^{1/3}\rceil\).\par
\textbf{For} each of the \(24\) patches \textbf{do}\par
\hspace*{1.3em}\textbf{For} \(x_0,y_0\in\{0,\ell,\ldots,1-\ell\}\) \textbf{do}\par
\hspace*{2.6em}Form \(B=[x_0,x_0+\ell]\times[y_0,y_0+\ell]\) and
store \(\bm c=(x_0+\ell/2,y_0+\ell/2)^T\).\par
This gives \(\ell^{-2}\) blocks per patch and \(24\ell^{-2}\) blocks in all.\par
\medskip
\textbf{Step 2. Compute three quantities for each block.}\par
\textbf{For} each block \(B\) \textbf{do}\par
\hangindent=3.5em\hspace*{1.3em}\makebox[2.2em][l]{(i)}In Table~\ref{tab:patches}, divide the offset pair for the patch by \(24\) to obtain \(\bm s\).\par
\hangindent=3.5em\hspace*{1.3em}\makebox[2.2em][l]{(ii)}Divide the last four pairs by \(24\). Use \eqref{mu} to compute \(\bm\mu(x,y)\) and \(\bm\mu(\bm c)\).\par
\hangindent=3.5em\hspace*{1.3em}\makebox[2.2em][l]{(iii)}Compute \(T_B\) by \eqref{target} using \(\rho\) from \eqref{rho}
and the full function \(\bm\mu(x,y)\) on \(B\).\par
\medskip
\textbf{Step 3. Assign the integer counts on all patches together.}\par
Use the cube net in Figure~\ref{fig:steps} with \(2/\ell\) lines per face.
Scan from top to bottom, from left to right on odd lines and right to left on even lines.
Label the blocks \(B_j\) in that order. Set \(S_0\gets0\).\par
\textbf{For} \(j=1,\ldots,24\ell^{-2}\) \textbf{do}\par
\hspace*{1.3em}Set \(S_j\gets S_{j-1}+T_{B_j}\) and set \(n_{B_j}\gets\lfloor S_j\rfloor-\lfloor S_{j-1}\rfloor\) by \eqref{allocation}.\par
\medskip
\textbf{Step 4. Place the points in each block.}\par
\textbf{For} \(j=1,\ldots,24\ell^{-2}\) \textbf{do}\par
\hspace*{1.3em}Take \(B=B_j\) and its patch map \(F\). Take the center \(\bm c\) of \(B\).\par
\hspace*{1.3em}Set \(M=\lceil\ell\sqrt N\,\rho(\bm c)-1/2\rceil\),
\(q=\lfloor n_B/(2M)\rfloor\) and \(r_B=n_B-2Mq\).\par
\hspace*{1.3em}\textbf{For} \(h=0,\ldots,M-1\) \textbf{do}\par
\hspace*{2.6em}Compute $q_h^-$ and $q_h^+$ by \eqref{layer-counts}. Compute \(H_h\) and \(y_{h+1}\) by \eqref{height}.\par
\hspace*{2.6em}Compute \(\bm p_{h,m}^-\) by \eqref{row:lower} for \(m=0,\ldots,q_h^--1\).\par
\hspace*{2.6em}Compute \(\bm p_{h,m}^+\) by \eqref{row:upper} for \(m=0,\ldots,q_h^+-1\).\par
\hspace*{1.3em}Label the positions \(\bm p_{h,m}^-\) and \(\bm p_{h,m}^+\) in the order computed as \(\bm p_{\lfloor S_{j-1}\rfloor+1},\ldots,\bm p_{\lfloor S_j\rfloor}\).\par
\hspace*{1.3em}Set \(\bm x_i=F(\bm p_i)\) for \(\lfloor S_{j-1}\rfloor<i\le\lfloor S_j\rfloor\) by \eqref{row:node}.\par
\medskip
\textbf{Return} \((\bm x_1,\ldots,\bm x_N)\).
\end{algorithm}

\par\medskip\noindent\textbf{Step 3. Order all blocks and compute the integer counts.}\quad
Use the cube net in Figure~\ref{fig:steps}. From left to right the four faces
in the strip have \(z_3=1,\ z_1=-1,\ z_3=-1,\ z_1=1\).
Attach \(z_2=-1\) above the first face and \(z_2=1\) below it.
Keep the original patch coordinates for point placement.

Start at the top left and reverse direction after every line.
Each face has \(2/\ell=2\lceil N^{1/3}\rceil\) lines, an even number.
Hence every change of line length occurs at the left edge, where
the faces align. Consecutive blocks always share a full side.

In this order label the blocks \(B_1,\ldots,B_{24\ell^{-2}}\).
Let \(S_j=\sum_{k=1}^j T_{B_k}\) be the running sum of the targets.
Starting with \(S_0=0\), compute
\begin{equation}\label{allocation}
 S_j=S_{j-1}+T_{B_j},\qquad
 n_{B_j}=\lfloor S_j\rfloor-\lfloor S_{j-1}\rfloor,
 \qquad 1\le j\le24\ell^{-2}.
\end{equation}
Carry the unrounded \(S_j\) to the next block.
Summing \eqref{allocation} shows that the first \(j\) blocks receive
exactly \(\lfloor S_j\rfloor\) points.

To see why the final count is \(N\), sum over the \(24\) patches in
their common coordinates. Table~\ref{tab:patches} and \eqref{mu} give
\[
 \sum_{\text{patches}}\bigl(\mu_1(x,y)-\tfrac12\bigr)
 =-\sum_{\text{patches}}\bigl(\mu_2(y,x)-\tfrac12\bigr)
 =-\tfrac43(1-x)(1-y).
\]
Indeed, at \((0,0)\) the first components sum to
\(8(8+16+8)/24=32/3\) and the second to \(40/3\).
At each other corner both sums are \(12\). Bilinear interpolation
gives the identity. For each patch, summing the integrals in
\eqref{target} over its blocks gives an integral over \([0,1]^2\).
After we interchange \(x\) and \(y\) in the integral containing
\(\partial_y\), the two sums of derivative terms cancel. The spherical
areas sum to one, so \(S_{24\ell^{-2}}=\sum_B T_B=N\).

\par\medskip\noindent\textbf{Step 4. Place the points in each block.}\quad
For \(B=B_j\), use \(\rho(\bm c)=\rho(c_1,c_2)\) at its center
\(\bm c=(c_1,c_2)^T\). Take \(M=\lceil\ell\sqrt N\,\rho(\bm c)-1/2\rceil\)
rows, rounding to the nearest integer with ties down.
Number the rows \(h=0,\ldots,M-1\) from bottom to top. Write
\(n_B=2Mq+r_B\) with \(0\le r_B<2M\).
Assign \(q\) points to each of the \(2M\) layers and one more to
each of the first \(r_B\) layers, counting from the bottom.
In row \(h\) the lower and upper layers have numbers \(2h+1\)
and \(2h+2\), respectively. Their point counts are
\begin{equation}\label{layer-counts}
 \layercounts
\end{equation}
At most one row has unequal layer counts. Starting at the bottom
\(y_0\) of \(B\), give each row a height proportional to its point count,
\begin{equation}\label{height}
 H_h=\ell\,\frac{q_h^-+q_h^+}{n_B},\qquad y_{h+1}=y_h+H_h .
\end{equation}
The heights sum to \(\ell\), so \(y_M=y_0+\ell\).
The two horizontal spacings are \(\ell/q_h^-\) and \(\ell/q_h^+\).
Counting from the left in each layer, compute the following positions
in the coordinates of the patch.
\begin{subequations}\label{row}
\begin{align}
 \text{Lower layer}\quad
 \bm p_{h,m}^{-}
 &=\begin{pmatrix}
 x_0+\dfrac{\ell}{q_h^-}\big(m+\mu_1(\bm c)-s_1\big)\\[4pt]
 y_h+H_h\big(\mu_2(\bm c)-s_2\big)
 \end{pmatrix},
 &0\le m<q_h^-,\label{row:lower}\\[5pt]
 \text{Upper layer}\quad
 \bm p_{h,m}^{+}
 &=\begin{pmatrix}
 x_0+\dfrac{\ell}{q_h^+}\big(m+\mu_1(\bm c)+s_1\big)\\[4pt]
 y_h+H_h\big(\mu_2(\bm c)+s_2\big)
 \end{pmatrix},
 &0\le m<q_h^+.\label{row:upper}
\end{align}
List the rows from bottom to top, taking the lower layer first in each
row and increasing \(m\) within each layer. The preceding blocks
contain \(\lfloor S_{j-1}\rfloor\) points by \eqref{allocation}.
Thus the positions in \(B_j\), in the order just specified, are
\(\bm p_{\lfloor S_{j-1}\rfloor+1},\ldots,\bm p_{\lfloor S_j\rfloor}\).
With \(F\) the map of the patch containing \(B_j\), set
\begin{equation}\label{row:node}
 \bm x_i=F(\bm p_i),\qquad
 \lfloor S_{j-1}\rfloor<i\le\lfloor S_j\rfloor .
\end{equation}
\end{subequations}
These index ranges are consecutive and cover \(1,\ldots,N\) exactly once.

\begin{remark}\label{rem:dependence}
All \(24\) patches use the same function \(\rho\) in \eqref{rho}.
The patch determines the map \(F\), the offset \(\bm s\) and the
function \(\bm\mu\) through Table~\ref{tab:patches} and
equations \eqref{map} and \eqref{mu}. Within a patch, the fractions
\(\bm\mu(\bm c)\pm\bm s\) in \eqref{frac} depend on the block \(B\)
only through its center \(\bm c\).
\end{remark}

\clearpage
\subsection{Sampling estimates for the initial points}
Let \(\bm x_1,\ldots,\bm x_N\) be the list returned by Algorithm~\ref{alg:patch}.
\begin{lemma}\label{all}
For each \(c>4/(\pi\sqrt3)\) there are an integer \(T\ge1\) and
constants \(a,C>0\) such that for integers \(t>T\), \(N\ge ct^2\)
the initial points in \eqref{row:node} are at least \(1/(30\sqrt N)\)
apart and satisfy the following estimates for all \(P\in\Pi_t\).
\begin{align}
 \left|\frac1N\sum_{i=1}^N P(\bm x_i)-\av P\right|
 &\le C N^{-25/48}\|P\|,\label{small}\\
 \frac1N\sum_{i=1}^N\eu{\grad P(\bm x_i)}
 &\ge a\|P\|,\label{lower}\\
 \frac1N\sum_{i=1}^N\sup_{\dist(\bm u,\bm x_i)\le r/\sqrt N}
 \eu{\grad P(\bm u)-\grad P(\bm x_i)}
 &\le Cr\|P\| \qquad\forall\,0<r\le1.\label{osc}
\end{align}
\end{lemma}
\begin{proof}
See Section \ref{sec:combine}.	
\end{proof}
On the boundary of \(\Omega\), estimates \eqref{lower} and \eqref{osc}
give a gain of order \(N^{-1/2}\). The error in \eqref{small} is smaller by a
factor of \(N^{-1/48}\).

\subsection{The final displacement}\label{sec:move}
\begin{proof}[Proof of Theorem~\ref{main}]
Take \(T,a,C\) from Lemma~\ref{all} and set
\(\lambda=\min\{1/120,a/(8C)\}\).
Choose an integer \(T_0(c)>T\) with
\(cT_0(c)^2>(8C/(a\lambda))^{48}\).
Then \(t\ge T_0(c)\) and \(N\ge ct^2\) imply
\(C\lambda\le a/8\) and \(CN^{-1/48}<a\lambda/8\).
Use the initial nodes in \eqref{row:node}.
For \(P\in\overline\Omega\) and \(1\le i\le N\), set
\[
 \bm g_i(P)=\frac{\grad P(\bm x_i)}
                  {\max\{a/2,\eu{\grad P(\bm x_i)}\}},\qquad
 \bm z_i(P,s)=\frac{\bm x_i+s\bm g_i(P)}{\eu{\bm x_i+s\bm g_i(P)}}
 \quad\text{for }0\le s\le\lambda/\sqrt N .
\]
Write \(\bm g_i=\bm g_i(P)\), \(\bm z=\bm z_i(P,s)\) and
\(\bm z_i(P)=\bm z_i(P,\lambda/\sqrt N)\). Tangency gives
\(1\le\eu{\bm x_i+s\bm g_i}^2=1+s^2\eu{\bm g_i}^2\le2\).
Both denominators are positive, so the endpoints depend continuously on \(P\).
Differentiating the normalization gives
\[
 \frac{\mathrm d\bm z}{\mathrm ds}
 =\frac{(\bm I_3-\bm z\bm z^T)\bm g_i}{\eu{\bm x_i+s\bm g_i}} .
\]
The projection and division can only decrease length. Thus the speed
is at most one and \(\dist(\bm z,\bm x_i)\le s\).

Take \(P\in\partial\Omega\), so \(\av P=0\) and \(\|P\|=1\).
The product \(\ip{\grad P(\bm x_i)}{\bm g_i}\) is nonnegative and
equals \(\eu{\grad P(\bm x_i)}\) whenever this length is at least \(a/2\).
Since \(\grad P(\bm z)\) is tangent, the chain rule and
Cauchy--Schwarz give
\[
 \begin{aligned}
 \frac{\mathrm d}{\mathrm ds}P(\bm z)
 &=\frac{\ip{\grad P(\bm z)}{\bm g_i}}{\eu{\bm x_i+s\bm g_i}}\ge\tfrac12\big(\eu{\grad P(\bm x_i)}-a/2\big)
       -\eu{\grad P(\bm z)-\grad P(\bm x_i)} .
 \end{aligned}
\]
Here the reciprocal denominator is at least \(1/2\) for the
nonnegative product at \(\bm x_i\) and at most one for the error.
Averaging and using \eqref{lower} and \eqref{osc} with \(r=\lambda\)
bounds the mean derivative below by
\(\tfrac12(a-a/2)-C\lambda\ge a/8\).
Integrating up to \(\lambda/\sqrt N\) and applying \eqref{small} at
\(s=0\) yields
\[
 \frac1N\sum_i P(\bm z_i(P))
 \ge\frac1{\sqrt N}\left(\frac{a\lambda}8-CN^{-1/48}\right)>0 .
\]
Lemma~\ref{degree} now gives a design. By Lemma~\ref{all} each pair
started at least \(1/(30\sqrt N)\) apart. Each point moved at most
\(\lambda/\sqrt N\), so the final distances are at least
\((1/30-2\lambda)/\sqrt N\ge1/(60\sqrt N)\).

Finally \(N=\lceil ct^2\rceil\) gives \(N(2,t)/t^2\le c+t^{-2}\)
for every \(t\ge T_0(c)\). Take the upper limit first and then
the infimum over \(c>4/(\pi\sqrt3)\) to get \eqref{eq:main-asymptotic}.
\end{proof}
\section{Proof of Lemma~\ref{all}}\label{tests}
\subsection{Separation and four analytic estimates}\label{integrate}
We first give a lower bound on the distance between any two initial
nodes and an upper bound on their number in a spherical cap.
Here \(\#\) denotes the number of indices in a set.
  
\begin{lemma}\label{capcount}
There is an absolute constant \(C>0\) such that, for all sufficiently
large integers \(N\), the nodes in \eqref{row:node} satisfy
\[
 \begin{aligned}
 \dist(\bm x_i,\bm x_j)&\ge\frac{1}{30\sqrt N}
                  &&\qquad\forall\,1\le i<j\le N,\\[2pt]
 \#\{1\le i\le N:\dist(\bm x_i,\bm z)\le L/\sqrt N\}&\le CL^2
                  &&\qquad\forall\,\bm z\in\Sph,\quad L\ge1 .
 \end{aligned}
\]
\end{lemma}
\begin{proof}
See Section \ref{pfcapcount}.	
\end{proof}

To estimate the gradient near each node, we use a weighted maximum.
For \(P\in\Pi_t\) and \(\bm z\in\Sph\) set
\begin{equation}\label{maximum}
 M_P(\bm z)=\max_{\bm x\in\Sph}
 \frac{\eu{\grad P(\bm x)}}{(1+\sqrt N\,\dist(\bm x,\bm z))^4}.
\end{equation}
\begin{lemma}\label{weighted}
There exist absolute constants \(C_0\ge1\), \(C>0\) such that for
all sufficiently large integers \(N\), all integers \(t\ge1\)
with \(t+1\le2\sqrt N\) and all \(P\in\Pi_t\),
\begin{equation}\label{summax}
 \begin{aligned}
  \av{M_P}&\le C_0\|P\|,\\
  \frac1N\sum_i M_P(\bm x_i)&\le C\av{M_P}.
 \end{aligned}
\end{equation}
Moreover, for every \(\bm z\in\Sph\) and \(0<r\le1\),
\begin{equation}\label{localosc}
 \sup_{\dist(\bm x,\bm z)\le r/\sqrt N}
 \eu{\grad P(\bm x)-\grad P(\bm z)}
 \le Cr M_P(\bm z).
\end{equation}
\end{lemma}
\begin{proof}
See Section \ref{pfweighted}.	
\end{proof}

\begin{lemma}\label{gradcontrol}
Let \(c>4/(\pi\sqrt3)\) and take \(C_0\) from \eqref{summax}.
There are an integer \(T\ge1\) and a constant \(L\ge1\) such that
for all integers \(t>T\), \(N\ge ct^2\) and all \(P\in\Pi_t\),
\begin{equation}\label{localgrad}
 \eu{\grad P(\bm z)}
 \le\frac{M_P(\bm z)}{2C_0}+
 L\max_{\dist(\bm x_i,\bm z)\le L/\sqrt N}\eu{\grad P(\bm x_i)}
 \qquad\forall\,\bm z\in\Sph .
\end{equation}
An empty maximum here is zero.
\end{lemma}
\begin{proof}
See Section \ref{pointwise-proof}.	
\end{proof}

\begin{remark}\label{rem:gradient}
Lemma~\ref{gradcontrol} explains how the samples capture large
gradients. If \(\eu{\grad P(\bm z)}\ge M_P(\bm z)/C_0>0\), the
first term in \eqref{localgrad} is at most half the left side.
Hence some sample \(\bm x_i\) satisfies
\[
 \dist(\bm x_i,\bm z)\le \frac L{\sqrt N},\qquad
 \eu{\grad P(\bm x_i)}\ge \frac1{2L}\eu{\grad P(\bm z)} .
\]
In particular, if \(\eu{\grad P}\) attains a positive maximum at
\(\bm z\), then \(M_P(\bm z)=\eu{\grad P(\bm z)}\) by
\eqref{maximum}, and the condition holds since \(C_0\ge1\).
For the estimate over the whole sphere, \eqref{summax} bounds the
integral of the first term in \eqref{localgrad} by \(\|P\|/2\).
\end{remark}

To estimate the integration error, write \(P=(P-Q)+Q\), where \(Q\)
is a local average at scale \(r=R/\sqrt N\), \(1\le R\le\sqrt N\).
Let \(\Phi\) be the probability density on \(\R^2\) proportional to
\(\exp(-1/(1-\eu{\bm v}^2))\) for \(\eu{\bm v}<1\) and zero elsewhere.
Writing \(\bm v=(v_1,v_2)^T\), define \(K:\R\to[0,1]\) by
\[
 K(s)=\left(\int_{\R^2}\Phi(\bm v)\cos(sv_1)\dd\bm v\right)^2 .
\]
For \(P\in\Pi_t\) and \(\bm x\in\Sph\), define
\begin{equation}\label{average}
\begin{aligned}
 Q(\bm x)&=\frac1{c_r}\int_{\Sph} K(\dist(\bm x,\bm z)/r)P(\bm z)
 \dd\sigma(\bm z),
\end{aligned}
\end{equation}
where
\[
 c_r=\int_{\Sph} K(\dist(\bm x,\bm z)/r)\dd\sigma(\bm z).
\]
Since \(K\) is continuous and \(K(0)=1\), we have \(c_r>0\).
Rotation invariance makes \(c_r\) independent of \(\bm x\), so
symmetry and Fubini's theorem give \(\av Q=\av P\).

\begin{lemma}\label{difference}
For each \(c>4/(\pi\sqrt3)\) there exist \(T\ge1\) and \(C>0\) such that
for every integer \(t>T\), every integer \(N\ge ct^2\) and
every \(P\in\Pi_t\), the average \eqref{average} with \(R=N^{1/48}\)
satisfies
\begin{equation}\label{high}
 \left|\frac1N\sum_i(P-Q)(\bm x_i)-\av{(P-Q)}\right|
 \le C N^{-13/24}\|P\| .
\end{equation}
\end{lemma}
\begin{proof}
See Section \ref{pfdifference}.	
\end{proof}

\begin{lemma}\label{smooth}
Let \(N\) be sufficiently large and let \(t\ge1\) be any integer.
For \(P\in\Pi_t\) and \(1\le R\le\sqrt N\), put \(r=R/\sqrt N\) and
define \(Q\) by \eqref{average}. Then the initial nodes \(\bm x_i\)
of \eqref{row:node} satisfy
\begin{equation}\label{low}
 \left|\frac1N\sum_{i=1}^N Q(\bm x_i)-\av Q\right|
 \le \frac{C}{\sqrt N}(N^{-1/6}+R^{-1})\|P\| ,
\end{equation}
where \(C\) is absolute.
\end{lemma}
\begin{proof}
See Section \ref{app:smooth}.	
\end{proof}

The first term in \eqref{low} comes from the block counts and spacings.
The second measures how much the derivatives of \(Q\) vary over
distances of order \(N^{-1/2}\).

\begin{remark}\label{rem:bandwidth}
The restriction \(c>4/(\pi\sqrt3)\) in Lemmas~\ref{gradcontrol}
and~\ref{difference} comes from the spacing of the rows.
At a point \((x,y)\) write \(F_x=\partial_x F\), \(F_y=\partial_y F\)
and let \(\theta\) be the angle between these vectors. Differentiating
\eqref{map} gives
\[
 \cos\theta=-\frac{(1-x)(1-y)}
 {\sqrt{1+(1-x)^2}\sqrt{1+(1-y)^2}},
 \qquad \frac\pi2\le\theta\le\frac{2\pi}3 .
\]
After magnification by \(\sqrt N\), the target spacings in
Section~\ref{placements} give two tangent vectors of equal length.
Indeed, by \eqref{map} and \eqref{rho},
\[
 d=\frac{\eu{F_x}}{\rho(y,x)}
   =\frac{\eu{F_y}}{\rho(x,y)}
   =\sqrt{\frac{8\pi}{\sin\theta}} .
\]
In this linear approximation, the spacing along a row is \(d\) and the distance between rows of
the same family is \(d\sin\theta\). Thus \(2\pi/d\) is the smaller
of the two reciprocal spacings. For \(N\ge ct^2\),
\[
 \frac{t^2}{N}\le\frac1c<\frac{\pi\sqrt3}{4}
 \le\frac\pi2\sin\theta=\left(\frac{2\pi}{d}\right)^2 .
\]
At the cube vertices, \(\theta=2\pi/3\) and the last inequality
is an equality. On this scale, the polynomial contributes frequencies
of length at most \(t/\sqrt N\). The strict gap leaves room for the cutoff in the
gradient estimate of Lemma~\ref{gradcontrol} and for the additional
bandwidth \(2/R\) of the averaging kernel in Lemma~\ref{difference}.
The latter proof uses this gap to exclude nonzero reciprocal
frequencies when applying Poisson summation to complete rows.
\end{remark}

\subsection{Proof of the sampling estimates}\label{sec:combine}
\begin{proof}[Proof of Lemma~\ref{all}]
Fix \(c>4/(\pi\sqrt3)\). Take \(T\ge2\) at least as large as the
thresholds in Lemmas~\ref{gradcontrol} and~\ref{difference}.
Increase \(T\) so that \(N\ge ct^2\) with \(t>T\) is large enough
for Lemmas~\ref{capcount}, \ref{weighted} and~\ref{smooth}.
Lemma~\ref{capcount} gives the stated separation. Also
\((t+1)/\sqrt N\le4/(3\sqrt c)<2\), so Lemma~\ref{weighted} applies.

For \eqref{small}, take \(R=N^{1/48}\). Since \(1\le R\le\sqrt N\),
Lemmas~\ref{difference} and~\ref{smooth} apply to the same \(Q\).
Write \(P=(P-Q)+Q\). Adding \eqref{high} and \eqref{low} gives
\[
 \left|\frac1N\sum_iP(\bm x_i)-\av P\right|
 \le C N^{-1/2}(N^{-1/24}+N^{-1/6}+N^{-1/48})\|P\|
 \le 3C N^{-25/48}\|P\|.
\]

For \eqref{lower}, integrate \eqref{localgrad} of Lemma~\ref{gradcontrol} in
\(\bm z\). The first term contributes at most \(\|P\|/2\) by
Lemma~\ref{weighted}. Bound the maximum by the sum over its cap.
The \(i\)-th gradient occurs precisely for centers within
\(L/\sqrt N\) of \(\bm x_i\). The boundary circle has area zero,
so \eqref{cap} gives
\[
 \|P\| \le \tfrac12\|P\|+
 L\sum_i\eu{\grad P(\bm x_i)}\sigma(B(\bm x_i,L/\sqrt N))
 \le\tfrac12\|P\|+\frac{L^3}{4N}\sum_i\eu{\grad P(\bm x_i)} .
\]
Subtracting and multiplying by \(4/L^3\) gives \eqref{lower} with
\(a=2/L^3\).

For \eqref{osc}, apply \eqref{localosc} of Lemma~\ref{weighted} at
each \(\bm z=\bm x_i\). After averaging, the right side is
\(Cr N^{-1}\sum_i M_P(\bm x_i)\). By both bounds in \eqref{summax}
this is at most \(C' r\|P\|\). Enlarging the common upper constant
in \eqref{small} and \eqref{osc} completes the proof.
\end{proof}

{\bf Use of Artificial Intelligence.} The authors used large language models to develop and refine the
construction of the initial nodes, to derive and check mathematical
arguments, and to prepare and revise the manuscript. The authors
take full responsibility for the mathematical correctness, originality,
and overall content of this work.

\Addresses
\par\bigskip

\newpage
\appendix
\addtocontents{toc}{\protect\setcounter{tocdepth}{1}}

\section{Geometry of the initial nodes}\label{app:valid}
We verify the block counts and spacings in Algorithm~\ref{alg:patch},
prove Lemma~\ref{capcount} and describe the nodes in a tangent plane.
\subsection{The spacing factor and the shared sides}
Write \(F_x=\partial F/\partial x\) and \(F_y=\partial F/\partial y\).
Let \(\theta\) be their angle, and let
\(J=\eu{F_x}\eu{F_y}\sin\theta\) be the surface area per unit
parameter area. Put \(d=\sqrt{8\pi/\sin\theta}\). These functions
are evaluated at the same point \((x,y)\) unless indicated otherwise.

As in Remark~\ref{rem:bandwidth}, \(d\) denotes a length in the plane.
Differentiate \eqref{map} and use that its numerator has derivatives
\(-\bm e_1,-\bm e_2\). The quotient rule gives
\[
 F_x=\frac{(F(x,y)F(x,y)^T-\bm I_3)\bm e_1}{\sqrt{1+(1-x)^2+(1-y)^2}},
 \qquad
 F_y=\frac{(F(x,y)F(x,y)^T-\bm I_3)\bm e_2}{\sqrt{1+(1-x)^2+(1-y)^2}}.
\]
Taking the three inner products gives the matrix
\[
 \frac{1}{[1+(1-x)^2+(1-y)^2]^2}
 \begin{pmatrix}
 1+(1-y)^2&-(1-x)(1-y)\\
 -(1-x)(1-y)&1+(1-x)^2
 \end{pmatrix}.
\]
Changing signs or permuting coordinates preserves these inner products
on the other patches.
Dividing the off-diagonal entry by the product of the column lengths gives
\begin{equation}\label{side}
 \cos\theta=-\frac{(1-x)(1-y)}{\sqrt{1+(1-x)^2}\sqrt{1+(1-y)^2}} .
\end{equation}
Both factors \((1-x)/\sqrt{1+(1-x)^2}\) and
\((1-y)/\sqrt{1+(1-y)^2}\) lie in \([0,1/\sqrt2]\). Hence \(\pi/2\le\theta\le2\pi/3\).
The numerator matrix has determinant
\[
 (1+(1-x)^2)(1+(1-y)^2)-(1-x)^2(1-y)^2=1+(1-x)^2+(1-y)^2 .
\]
Taking the square root of the determinant of the full matrix gives
\begin{equation}\label{area}
 \begin{aligned}
 J&=[1+(1-x)^2+(1-y)^2]^{-3/2},\\
 \dd\sigma&=\frac{J}{4\pi}\dd x\dd y.
 \end{aligned}
\end{equation}
Since \(\eu{F_y}^2/d^2=J\eu{F_y}/(8\pi\eu{F_x})\), substitution
of the diagonal entries and \eqref{area} in this identity gives
\eqref{rho} after taking the positive square root. Exchanging
\(x\) and \(y\) yields the other direction. Thus
\begin{equation}\label{scales}
 \begin{aligned}
 \rho(x,y)&=\frac{\eu{F_y}}d,\\
 \rho(y,x)&=\frac{\eu{F_x}}d,\\
 J&=8\pi\rho(x,y)\rho(y,x).
 \end{aligned}
\end{equation}
The last equality uses \(d^2\sin\theta=8\pi\).
Thus the horizontal spacing \(1/(\sqrt N\,\rho(y,x))\) and the
vertical spacing \(1/(\sqrt N\,\rho(x,y))\) both give length \(d/\sqrt N\)
under the linear approximation to \(F\). The scaled parallelogram
with side length \(d\) and angle \(\theta\) has area \(8\pi\).

For each side \(e\) of a parameter square, measure the mean fraction
\(\mu_e\) and offset \(s_e\) inwards from \(e\). At \((x,y)\in e\)
define them and the corresponding factor \(\rho_e\) in \eqref{target} by
\[
 (\mu_e,s_e,\rho_e)=
 \begin{cases}
  (\mu_1, s_1,\rho(x,y)),& e=\{x=0\},\\
  (1-\mu_1,-s_1,\rho(x,y)),& e=\{x=1\},\\
  (\mu_2, s_2,\rho(y,x)),& e=\{y=0\},\\
  (1-\mu_2,-s_2,\rho(y,x)),& e=\{y=1\}.
 \end{cases}
\]

\begin{lemma}\label{edge}
Let \(F,\widetilde F\) map two parameter squares onto adjacent patches.
Suppose their sides \(e,e'\) satisfy \(F(e)=\widetilde F(e')\).
For all \(\bm p\in e,\ \bm p'\in e'\) with \(F(\bm p)=\widetilde F(\bm p')\),
\[
 \mu_e(\bm p)+\mu_{e'}(\bm p')=1,\qquad |s_e|=|s_{e'}|,\qquad
 \rho_e(\bm p)=\rho_{e'}(\bm p').
\]
The pointwise cancellation of the boundary terms in \eqref{target} takes the form
\begin{equation}\label{flux}
 \rho_e(\bm p)(\tfrac12-\mu_e(\bm p))+\rho_{e'}(\bm p')(\tfrac12-\mu_{e'}(\bm p'))=0 .
\end{equation}
\end{lemma}
\begin{proof}
The mean fractions vary linearly along a side, so checking their
endpoints suffices. Across \(x=1\) the entry \(1-x\) changes to \(x-1\).
In the corresponding rows of Table~\ref{tab:patches} the first entries in
each of the columns for \((1,0)\) and \((1,1)\) sum to \(24\).
Thus the two values of \(\mu_1\) sum to one at each endpoint.
Across \(y=1\) the entry \(1-y\) changes to \(y-1\). The second entries
in each of the columns for \((0,1)\) and \((1,1)\) likewise sum
to \(24\), giving the same conclusion for \(\mu_2\).
The offsets are unchanged in both cases.

On a cube edge, take the two fixed coordinate indices \(k<k'\).
At a vertex, read the component of \(\bm\mu(0,0)\) normal to
the edge in each parameter square. At the midpoint,
use \(\bm\mu(0,1)\) or \(\bm\mu(1,0)\), as appropriate.
Table~\ref{tab:edges} lists these values from Table~\ref{tab:patches}
in the order of faces \(k,k'\). At the midpoint we use
the half-edge on which the varying cube coordinate is positive.
\begin{table}[!t]
\caption{Inward means and absolute offsets on a cube edge.}\label{tab:edges}
\centering
\small
\renewcommand{\arraystretch}{1.1}
\begin{tabular}{@{}l*{3}{>{$}c<{$}}@{}}
\toprule
Fixed coordinates \((k,k')\)&(1,2)&(1,3)&(2,3)\\
\midrule
\(24\times\) means at the vertex &(8,16)&(16,8)&(8,16)\\
\(24\times\) means at the midpoint &(11,13)&(9,15)&(10,14)\\
\(24\times\) absolute offsets &(1,1)&(3,3)&(2,2)\\
\bottomrule
\end{tabular}
\end{table}
For example, for \((1,3)\) take the second component on face \(1\)
and the first on face \(3\). On the negative half-edge the midpoint
entries exchange places and the other two rows stay unchanged.
Every pair of means sums to one after division by \(24\).

The two parameters along the common side agree up to reversal,
so the tangential derivatives have equal lengths. The two values
of \(d\) agree by \eqref{side}, since the absolute values of the
varying cube coordinates agree up to order. Dividing the derivative
lengths by \(d\) gives \(\rho_e=\rho_{e'}\) by \eqref{scales}.
In \eqref{target} the left and right boundary terms are
\(-(\mu_1-\tfrac12)\rho(x,y)\) and \((\mu_1-\tfrac12)\rho(x,y)\),
respectively. Both take the form \(\rho_e(\tfrac12-\mu_e)\).
The same holds on the horizontal sides with \(\mu_2,\rho(y,x)\).
Thus the sum in \eqref{flux} is \(\rho_e(1-\mu_e-\mu_{e'})=0\).
\end{proof}

\subsection{Block counts and node spacing}\label{app:counts}
\begin{lemma}\label{counts}
Let \(B^\circ\) denote the interior of \(B\).
For all sufficiently large integers \(N\), each block
\(B\) in Algorithm~\ref{alg:patch} satisfies the following bounds
for \(0\le h<M\) and both signs.
\begin{enumerate}
\item The row count and the number of points per layer satisfy
\[
 \frac{N^{1/6}}{20}\le M\le\frac{N^{1/6}}4,\qquad
 \frac{N^{1/6}}{20}\le q_h^\pm\le\frac{N^{1/6}}4 .
\]
\item The block counts satisfy
\[
 \begin{gathered}
 \#\{1\le i\le N:\bm x_i\in F(B^\circ)\}
 =\sum_{h=0}^{M-1}(q_h^-+q_h^+)=n_B,\\
 \frac{N^{1/3}}{200}\le n_B\le\frac{N^{1/3}}8,\qquad
 \sum_B n_B=N .
 \end{gathered}
\]
\item The horizontal spacings and row heights satisfy
\[
 \frac4{\sqrt N}\le \frac{\ell}{q_h^\pm}\le\frac{20}{\sqrt N},\qquad
 \frac4{\sqrt N}\le H_h\le\frac{20}{\sqrt N}.
\]
\end{enumerate}
\end{lemma}
\begin{proof}
Step~3 of Section~\ref{placements} gives \(S_{24\ell^{-2}}=N\).
Summing \eqref{allocation} therefore gives
\(\sum_B n_B=\lfloor S_{24\ell^{-2}}\rfloor-\lfloor S_0\rfloor=N\).
Subtract \(T_{B_j}=S_j-S_{j-1}\) in \eqref{allocation} to obtain
\begin{equation}\label{rounderr}
 n_{B_j}-T_{B_j}=(S_{j-1}-\lfloor S_{j-1}\rfloor)-(S_j-\lfloor S_j\rfloor).
\end{equation}
Each fractional part is in \([0,1)\), so \(|n_B-T_B|<1\).
Multiplying by arbitrary numbers \(a_{B_j}\) and collecting terms
with the same \(S_j\) gives
\begin{equation}\label{eq:prefix}
 \sum_B(n_B-T_B)a_B
 =\sum_{j=1}^{24\ell^{-2}-1}(S_j-\lfloor S_j\rfloor)
                         (a_{B_{j+1}}-a_{B_j}).
\end{equation}
The end terms vanish because \(S_0=0\) and \(S_{24\ell^{-2}}=N\).

\noindent\textup{(i)} By \eqref{rho}, for \(0\le x,y\le1\),
\[
 \frac1{16}<\frac1{\sqrt{8\pi}\,54^{1/4}}
 \le \rho(x,y)\le\frac1{\sqrt{8\pi}}<\frac14.
\]
Indeed, the denominator inside the fourth root is at most
\(2\cdot3^3=54\) and at least the numerator, which is at least one.
By \eqref{gridcell},
\(\ell=N^{-1/3}(1+O(N^{-1/3}))\), so
\(\ell\sqrt N=N^{1/6}+O(N^{-1/6})\).
Rounding in Step~4 gives
\[
 M=\ell\sqrt N\,\rho(c_1,c_2)+O(1)
   =N^{1/6}\rho(c_1,c_2)+O(1).
\]
Dividing by \(N^{1/6}\) proves the bounds for \(M\) for large \(N\).

The derivatives in \eqref{target} are bounded and
\(J(x,y)=J(\bm c)+O(\ell)\) on \(B\). By \eqref{area},
\eqref{scales} and \eqref{rounderr},
\[
 \begin{aligned}
 n_B&=\frac{N\ell^2}{4\pi}J(\bm c)+O(1+\sqrt N\,\ell^2+N\ell^3)\\
    &=2N\ell^2\rho(c_1,c_2)\rho(c_2,c_1)+O(1).
 \end{aligned}
\]
Substituting \(\ell\sqrt N\,\rho(c_1,c_2)=M+O(1)\) changes the
leading term by \(O(\ell\sqrt N)=O(M)\). Divide by \(2M\) and
use \eqref{layer-counts} to obtain
\begin{equation}\label{blockcounts}
 q_h^\pm=\frac{n_B}{2M}+O(1)
 =\ell\sqrt N\,\rho(c_2,c_1)+O(1)
 =N^{1/6}\rho(c_2,c_1)+O(1).
\end{equation}
The same bounds on \(\rho\) give (i), uniformly in \(B,h\) and the sign.

\noindent\textup{(ii)} Exactly \(r_B\) of the \(2M\) layers have
\(q+1\) points. The others have \(q\), so
\[
 \sum_{h=0}^{M-1}(q_h^-+q_h^+)=2Mq+r_B=n_B .
\]
By \eqref{height} the rows fill \(B\). By \eqref{frac} and
\eqref{row:lower}--\eqref{row:upper}, every point lies strictly
inside its row and block. The spherical block interiors are disjoint.
This proves the counting identity. Part (i) bounds the sum between
\(2(N^{1/6}/20)^2\) and \(2(N^{1/6}/4)^2\). The total over all
blocks was computed above.

\noindent\textup{(iii)} Both \(n_B/M\) and \(q_h^-+q_h^+\) lie in
\([2q,2q+2]\) by \eqref{layer-counts}. Thus \eqref{height} and (i) give
\begin{equation}\label{rowheights}
 \left|\frac1{H_h}-\frac M\ell\right|
 =\frac{|n_B-M(q_h^-+q_h^+)|}{\ell(q_h^-+q_h^+)}
 \le\frac{2M}{\ell(q_h^-+q_h^+)}=O(N^{1/3}).
\end{equation}
Dividing the formulas for \(q_h^\pm\) and \(M\) in (i) by \(\ell\)
gives rounding errors \(O(1/\ell)=O(N^{1/3})\).
Replacing the center by any \((x,y)\in B\) changes \(\sqrt N\,\rho\)
by \(O(\sqrt N\,\ell)=O(N^{1/6})\), since \(\rho\) has bounded
derivatives. Thus
\begin{equation}\label{spacings}
 \begin{aligned}
 q_h^\pm/\ell&=\sqrt N\,\rho(y,x)+O(N^{1/3}),\\
 H_h^{-1}&=\sqrt N\,\rho(x,y)+O(N^{1/3}).
 \end{aligned}
\end{equation}
After division by \(\sqrt N\) the errors are \(O(N^{-1/6})\).
The uniform bounds on \(\rho\) in (i) put both ratios in
\([1/20,1/4]\) for large \(N\). Taking reciprocals proves (iii).
\end{proof}

\subsection{Proof of Lemma~\ref{capcount}}\label{pfcapcount}
\begin{proof}
For a unit vector the largest absolute coordinate is at least
\(1/\sqrt3\). Between two vectors this largest absolute coordinate
changes by at most their Euclidean distance. Subtracting the two
cube points, first changing the numerator and then the denominator,
therefore gives
\begin{equation}\label{inverse-lip}
 \left\lVert\frac{\bm x}{\max_j|x_j|}-\frac{\bm z}{\max_j|z_j|}\right\rVert_{\ell_2}
 \le(\sqrt3+3)\eu{\bm x-\bm z}\le5\dist(\bm x,\bm z).
\end{equation}
On a single patch the two varying cube coordinates agree with the
parameter coordinates up to signs and translations. Thus \eqref{inverse-lip}
bounds the distance in the parameter square by five times the spherical
distance.

By Lemma~\ref{counts}(iii), every horizontal spacing and row height
exceeds \(1/\sqrt N\). Points in one layer are at least one spacing apart. The two layers of row \(h\) are separated vertically
by \(2s_2H_h\ge H_h/6\) by Table~\ref{tab:patches}. Each fraction in \eqref{frac}
lies in \([5/24,19/24]\), so each point is at least \(5/(24\sqrt N)\)
from every side of its row rectangle. Points in different rows or
blocks of one patch have a row or block boundary between them.
It follows that any two parameter points in one patch are at least
\(1/(6\sqrt N)\) apart, giving spherical distance at least
\(1/(30\sqrt N)\).

For points in different patches, a shortest spherical arc between
them first meets the boundary of the starting patch at some \(F(\bm u)\)
with \(\bm u\) on the boundary of its square. The initial parameter
point is at least \(5/(24\sqrt N)\) from that boundary. Applying
\eqref{inverse-lip} to the starting point and \(F(\bm u)\) gives
a lower bound \(1/(24\sqrt N)>1/(30\sqrt N)\) for the length of
this part of the arc.

For the second estimate, the open caps of radius \(1/(60\sqrt N)\)
about the nodes are pairwise disjoint by the first estimate. Those
whose centers are within \(L/\sqrt N\) of \(\bm z\) lie in the cap
of radius \((L+1/60)/\sqrt N\) about \(\bm z\). Dividing the area
bounds in \eqref{cap} gives
\[
 \#\{i:\dist(\bm x_i,\bm z)\le L/\sqrt N\}
 \le \frac{(L+1/60)^2}{4N}\, 60^2\pi^2N
 \le CL^2 \qquad\forall\,L\ge1 .\qedhere
\]
\end{proof}

\subsection{Coordinates in the tangent plane}\label{tan}
Fix \(\bm z\in\Sph\) and use orthonormal axes to identify
\(\R^2\) with the plane in \(\R^3\) perpendicular to \(\bm z\).
Set \(E_{\bm z}(\bm0)=\bm z\).
For \(\bm u\ne\bm0\), move from \(\bm z\) in this direction along the
great circle through the angle \(\eu{\bm u}/\sqrt N\). This gives
\[
 E_{\bm z}(\bm u)=\cos(\eu{\bm u}/\sqrt N)\bm z+
 \frac{\sin(\eu{\bm u}/\sqrt N)}{\eu{\bm u}}
       \bm u.
\]
In particular,
\[
 \dist(E_{\bm z}(\bm u),\bm z)\le\eu{\bm u}/\sqrt N
 \quad\forall\,\bm u\in\R^2 .
\]
Indeed, distance is at most the length traveled. Equality holds for
\(\eu{\bm u}\le\pi\sqrt N\), since an arc of length at most \(\pi\)
is shortest. The disk \(\eu{\bm u}<\pi\sqrt N\)
covers the sphere except for \(-\bm z\) exactly once. To see this,
for \(\bm x\ne\bm z,-\bm z\) put \(s=\dist(\bm x,\bm z)\).
The unique tangent vector in this disk mapping to \(\bm x\) is
\[
 \sqrt N\,s\,\frac{\bm x-\cos s\,\bm z}{\sin s}.
\]
Write \(\bm u_i\) for the resulting planar coordinates of \(\bm x_i\),
using zero at the center and any tangent coordinate of length \(\pi\sqrt N\)
at the antipode. The estimates are uniform in the center and axes.
For \(\eu{\bm u}\le\sqrt N\), the Taylor bounds for sine and cosine give
\[
 E_{\bm z}(\bm u)=\bm z+\frac{\bm u}{\sqrt N}
             +O\bigl(\eu{\bm u}^2/N\bigr)
\]
under the above identification.

We will use the same averaging identity twice. For any continuous
\(H\) on \(\Sph\) and any radial weight with
\(\int_0^\infty |w(s)|s\dd s<\infty\),
\begin{equation}\label{radial-mean}
 \int_{\Sph}\int_{\R^2}w(\eu{\bm u})H(E_{\bm z}(\bm u))
       \dd\bm u\dd\sigma(\bm z)
 =2\pi\left(\int_0^\infty w(s)s\dd s\right)\av H .
\end{equation}
Indeed, at each radius \(s\), average first over the unit directions
at \(\bm z\) and then over \(\bm z\). This gives a rotation-invariant
probability distribution of the endpoint on the sphere, independent
of the choice of axes. To see that its average of \(H\) is \(\av H\),
observe that it gives equal mass to all caps of the same radius.
Integrating these masses over the cap centers against \(\sigma\)
shows by Fubini that each mass equals the normalized cap area.
Thus the two averages agree on cap indicators and hence on averages
of \(H\) over small caps, again by Fubini. These converge uniformly
to \(H\) as the radius tends to zero. Polar integration in \(s\)
now gives \eqref{radial-mean}.

\subsection{The planar rows near a block boundary}

In orthonormal coordinates a \emph{family of rows} consists of the points
\begin{equation}\label{rowfamily}
 \big(d(m+a_j),\,d\sin\theta\,(j+b)\big)^T,\qquad m,j\in\Z .
\end{equation}
The height shift \(b\) is fixed. The horizontal shift \(a_j\) may
change from row to row. A translation changes only these shifts.
We take \(d^2\sin\theta=8\pi\) and \(\pi/2\le\theta\le2\pi/3\).
The reciprocal spacings therefore satisfy
\begin{equation}\label{period}
 \min\{(2\pi/d)^2,(2\pi/(d\sin\theta))^2\}
 =\frac{\pi}{2}\sin\theta\ge\frac{\pi\sqrt3}{4}.
\end{equation}
We also use two translates of a single lattice,
\begin{equation}\label{pair}
 \Lambda=\bm A\Z^2\ \cup\ (\bm A\Z^2+2\bm A\bm s),
\end{equation}
where \(\bm A=[\bm u\ \bm v]\) has columns of length \(d\) making
angle \(\theta\), and \(\bm s\) is an offset from Table~\ref{tab:patches}.
An open cone consists of the rays from a vertex in an open interval
of directions of positive length, with the vertex omitted.

In a sum we may change the order of the points, keeping repeated entries separate.
This does not change the numbering in Algorithm~\ref{alg:patch}.

\begin{lemma}\label{geometry}
Take the nodes in \eqref{row:node} and their coordinates \(\bm u_i\)
in Section~\ref{tan} at any \(\bm z\in\Sph\), in any orthonormal axes.
The following statements hold.
\begin{enumerate}
\item For all sufficiently large \(N\) and \(1\le L\le N^{1/24}\),
there are two families \eqref{rowfamily} with common \(d,\theta\),
possibly in different orthonormal axes. List their entries together
as \(\bm v_1,\bm v_2,\ldots\). We can order the two lists so that
for some \(0\le k\le N\)
\begin{equation}\label{rowcomparison}
 \begin{aligned}
 \eu{\bm u_i-\bm v_i}&\le CLN^{-1/6} &&\forall\,1\le i\le k,\\
 \eu{\bm u_i}&>L &&\forall\,k<i\le N,\\
 \eu{\bm v_i}&>L &&\forall\,i>k.
 \end{aligned}
\end{equation}
The constant is independent of \(L\), the center and the axes. The first \(k\)
pairs include every point of either list in the closed disk of radius \(L\).
\item For any sequence \(N\to\infty\), with centers and axes
allowed to vary, one can choose a subsequence \(N_j\), a vector \(\bm h\),
a set \(\Lambda\) as in \eqref{pair} and an open cone \(U\) such that
\begin{equation}\label{conelimit}
 \lim_{j\to\infty}\min_{1\le i\le N_j}
 \eu{\bm u_i^{(N_j)}-\bm p}=0
 \qquad\text{for every }\bm p\in(\bm h+\Lambda)\cap U .
\end{equation}
The superscript records the size of the list.
\end{enumerate}
\end{lemma}

\begin{proof}
\textbf{(i) Approximation by two families of rows.}
We first compare the nodes with planar points in each block meeting
a common point on the cube. We then join the rows across the block
boundaries to obtain the two families in \eqref{rowcomparison}.

\par\smallskip\noindent\textbf{Step 1. Choose a common point and tangent directions.}\enspace
Of the three coordinates of \(\bm z/\max_j|z_j|\), at least
one is \(1\) or \(-1\), hence belongs to \(\ell\Z\). Choose
\(R_*\in\{L,100L,10^4L\}\) so that none of the three distances to
\(\ell\Z\) belongs to
\[
 (R_*/\sqrt N,100R_*/\sqrt N].
\]
The three candidate intervals are disjoint and there are at most two
positive distances. Round each coordinate within \(R_*/\sqrt N\)
of a grid value to that value. The rounded point is on the cube.
Any grid plane not containing it is more than \(100R_*/\sqrt N\)
away for large \(N\), since \(\ell\sqrt N/R_*\ge N^{1/8}/(2\cdot10^4)\).
Use all closed blocks containing the rounded point.

Write \(\bm w\) for its radial projection and \(\bm o\) for the
coordinates of \(\bm w\) at \(\bm z\) in Section~\ref{tan}.
The cube point moved at most \(\sqrt3 R_*/\sqrt N\).
Dividing two vectors of lengths at least one by their lengths
increases their distance by a factor of at most two, by the triangle
inequality and the reverse triangle inequality. An arc of length at
most \(\pi\) is at most \(\pi/2\) times its chord. Thus
\[
 \eu{\bm o}=\sqrt N\,\dist(\bm w,\bm z)\le\pi\sqrt3 R_*<6R_* .
\]
Let \(\bm O\) rotate \(\bm w\) to \(\bm z\) through the smaller
angle, taking the identity when they agree. In each chosen block
let \((x_*,y_*)\) be the coordinates of the rounded point. Evaluate
\(F_x,F_y,\mu_1,\mu_2,d,\theta\) without arguments at this point and set
\[
 \bm u=d\,\bm O F_x/\eu{F_x},\qquad
 \bm v=d\,\bm O F_y/\eu{F_y}.
\]
The two varying absolute cube coordinates are the same up to order
on the incident faces. Thus \eqref{side} gives the same \(d,\theta\)
for all these blocks.
Express the two columns in the chosen axes at \(\bm z\). For
\(\bm A=[\bm u\ \bm v]\) we have
\(|\det\bm A|=d^2\sin\theta=8\pi\).

\par\smallskip\noindent\textbf{Step 2. Write the planar points and the index bounds for each block.}\enspace
Let \(G\) be linear between successive row boundaries, with
\(G(y_h)=h\) for \(0\le h\le M\). The slope in row \(h\) is
\(1/H_h\). Thus by \eqref{spacings} every secant slope is
\(\sqrt N\,\rho(x_*,y_*)+O(N^{1/3})\), since it is a weighted
average of the slopes it crosses. Use \eqref{layer-counts} to define
\(q_h^\pm\) also for \(h\in\Z\) outside the block. These
values are still \(q\) or \(q+1\), so the first estimate in
\eqref{spacings} still holds.

For each sign and \(m,h\in\Z\), take the planar point
\begin{equation}\label{phase}
 \bm o+a\bm u+b\bm v,\qquad
 a=m+\mu_1\pm s_1-q_h^\pm\frac{x_*-x_0}{\ell},\qquad
 b=h+\mu_2\pm s_2-G(y_*).
\end{equation}
Keep only the index bounds for the sides through the rounded
point. In Table~\ref{tab:sides}, use every row whose condition holds.
In each such row the index bound and the sign condition are
equivalent by \eqref{phase}, since the fractions in \eqref{frac}
lie in \((0,1)\) and \(G(y_0)=0,\ G(y_0+\ell)=M\).
\begin{table}[!t]
\caption{Index bounds and inward fractions by side.}\label{tab:sides}
\centering
\small
\renewcommand{\arraystretch}{1.15}
\begin{tabular}{@{}l*{4}{>{$}c<{$}}@{}}
\toprule
Side & \text{Condition} & \text{Index bound} & \text{Direction} & \text{Inward fraction}\\
\midrule
Left   & x_*=x_0       & m\ge0      & a>0 & \mu_1\pm s_1\\
Right  & x_*=x_0+\ell  & m<q_h^\pm  & a<0 & 1-\mu_1\mp s_1\\
Bottom & y_*=y_0       & h\ge0      & b>0 & \mu_2\pm s_2\\
Top    & y_*=y_0+\ell  & h<M        & b<0 & 1-\mu_2\mp s_2\\
\bottomrule
\end{tabular}
\end{table}
These directions describe the sector occupied by each block at
\(\bm o\). Indeed, the projection has inverse
\(\bm x\mapsto\bm x/\max_j|x_j|\), so the projected blocks
cover a neighborhood of \(\bm w\) with disjoint interiors.
Their sides are great-circle arcs because each straight cube edge
or grid segment and the origin lie in a plane. A short arc from
\(\bm w\) away from the side directions enters exactly one block.
The common rotation takes these tangent sectors to the sectors in Table~\ref{tab:sides}.

\par\smallskip\noindent\textbf{Step 3. Pair the points in the disk and bound their distances.}\enspace
For each chosen block and sign take the indices allowed by
Table~\ref{tab:sides} for which
\[
 \max\{|a|,|b|\}\le 2R_* .
\]
We check that these indices give actual nodes and include every point
of either list in the disk of radius \(L\).
By Lemma~\ref{counts}(iii), both \(q_h^\pm/\ell\) and every slope
of \(G\) lie in \([\sqrt N/20,\sqrt N/4]\) for large \(N\).
The bound also holds for the extended counts by \eqref{blockcounts}
and the same uniform bounds on \(\rho\).
In these units the distances to the four sides are
\[
 q_h^\pm\frac{x_*-x_0}{\ell},\quad
 q_h^\pm\frac{x_0+\ell-x_*}{\ell},\quad G(y_*),\quad M-G(y_*).
\]
Each omitted side has distance greater than \(5R_*\), since its
parameter distance exceeds \(100R_*/\sqrt N\). Thus adding \(a,b\)
to the horizontal and vertical coordinates cannot cross an omitted
side. The retained bounds already give the correct signs. By
\eqref{phase} this means
\[
 0<m+\mu_1\pm s_1<q_h^\pm,\qquad 0<h+\mu_2\pm s_2<M.
\]
As the fractions lie in \((0,1)\), these are exactly the index
bounds for actual nodes.

For any actual node in a chosen block, its parameter point \((x,y)\)
satisfies, by \eqref{row:lower} and \eqref{row:upper},
\[
 \begin{aligned}
 (q_h^\pm/\ell)(x-x_*)&=a+\mu_1(\bm c)-\mu_1,\\
 G(y)-G(y_*)&=b+\mu_2(\bm c)-\mu_2 .
 \end{aligned}
\]
Both differences of fractions are \(O(\ell)\) by \eqref{mu}.
If \(\eu{\bm u_i}\le L\), its cube point is within
\((5L+\sqrt3 R_*)/\sqrt N<7R_*/\sqrt N\) of the rounded point
by \eqref{inverse-lip}. No grid plane missing the rounded point
separates them, so the block is among those chosen. The upper slope
bound gives \(\max\{|a|,|b|\}\le 7R_*/4+O(\ell)<2R_*\).
If instead \(\eu{\bm o+a\bm u+b\bm v}\le L\), projecting
perpendicular to each column gives
\[
 \max\{|a|,|b|\}\le (L+\eu{\bm o})/(d\sin\theta)<2R_* ,
 \qquad d\sin\theta=\sqrt{8\pi\sin\theta}>4 .
\]

For all the selected indices the lower slope bound now gives
\(|x-x_*|+|y-y_*|\le CR_*/\sqrt N\). In the two identities above,
replacing each slope by its main term in \eqref{spacings} costs at
most \(CN^{1/3}R_*/\sqrt N\). Multiplying by \(\bm u,\bm v\)
respectively and adding, we obtain from \eqref{scales}
\[
 a\bm u+b\bm v
 =\sqrt N\,\bm O\big(F_x(x-x_*)+F_y(y-y_*)\big)
   +O(R_*N^{-1/6}+\ell).
\]
The bounded derivatives of \(F\) give \(\eu{\bm u_i}=O(R_*)\).
The rotation changes the displayed main term by at most its length
times the angle \(\eu{\bm o}/\sqrt N\). Taylor's formula for \(F\)
and then for \(E_{\bm z}\) in Section~\ref{tan} gives
\[
 \begin{aligned}
 \sqrt N\,\bm O\big(F_x(x-x_*)+F_y(y-y_*)\big)
 &=\sqrt N(\bm x_i-\bm w)+O(R_*^2/\sqrt N)\\
 &=\bm u_i-\bm o+O(R_*^2/\sqrt N).
 \end{aligned}
\]
Since \(R_*\le10^4 L\), \(1\le L\le N^{1/24}\) and
\(\ell\le N^{-1/3}\), the total error is \(O(LN^{-1/6})\).
Let \(k\) be the number of selected pairs. List them first, once
per block, sign and index pair. Every unpaired point in either list
has norm greater than \(L\), as shown above. This proves the three
estimates in \eqref{rowcomparison} for the planar points in \eqref{phase}.

\par\smallskip\noindent\textbf{Step 4. Join the rows across sides and corners.}\enspace
It remains to show that the full list of planar points consists of
two families of the form \eqref{rowfamily}. We now use all indices
allowed by Table~\ref{tab:sides}, measuring
positions from \(\bm o\). If \(x_0<x_*<x_0+\ell\), then at every
allowed \(h\) the index \(m\) runs through \(\Z\). Take \(\bm u\)
horizontal with \(\bm v\) pointing upwards. Thus each sign gives
complete rows with spacing \(d\) along a row and signed heights
\(d\sin\theta\,(h+\mu_2\pm s_2-G(y_*))\). The horizontal shifts may vary
with \(h\), as allowed in \eqref{rowfamily}.

At \(x_*=x_0\) use the column index \(m\), and at \(x_*=x_0+\ell\)
use \(m-q_h^\pm\). For fixed \(h\) the first runs through all
nonnegative integers and the second through all negative integers,
each exactly once. Therefore the
points for each sign are precisely the part in the block's sector of
\[
 \bm A\big(\Z^2+\bm\mu(x_*,y_*)\pm\bm s-(0,G(y_*))^T\big).
\]
On an open vertical side \(h\) is unrestricted, giving complete
rows parallel to \(\bm v\). At a grid corner \(G(y_*)\) is an
integer, so the translates reduce to
\(\bm A(\Z^2+\bm\mu(x_*,y_*)\pm\bm s)\). No point lies on a
bounding ray, since both fractions lie in \((0,1)\).
Within a patch these translates agree across all incident sectors.
They fill the plane at an interior grid corner and a half-plane at
an interior point of a patch side.

In all the half-plane cases, take the common side as horizontal.
The row distances divided by \(d\sin\theta\) are the nonnegative
integers plus the inward fraction in Table~\ref{tab:sides}. Opposite
fractions are complementary for the same sign within a patch and,
by Lemma~\ref{edge}, after pairing the signs across patches.
For an inward fraction \(b\) and its complement the signed heights
in these units are \(n+b\) and \(-n-1+b\), \(n\ge0\). They give
all \(j+b\), \(j\in\Z\), proving \eqref{rowfamily} along the side.
At a cube vertex let \(\bm w_1,\bm w_2,\bm w_3\) be the outgoing
tangent vectors after rotation, of length \(d\), indexed by the
coordinate whose absolute value decreases. By \eqref{side} the
angles are \(120^\circ\), hence
\[
 \eu{\bm w_1+\bm w_2+\bm w_3}^2=3d^2+6d^2\cos(120^\circ)=0.
\]
Any two generate the same lattice. Substitute
\(\bm w_3=-\bm w_1-\bm w_2\) into the translations from Table~\ref{tab:patches}.
Table~\ref{tab:vertex} gives the resulting coordinates in the common
basis \((\bm w_1,\bm w_2)\).
\begin{table}[!t]
\caption{Translations at a cube vertex in the basis
\((\bm w_1,\bm w_2)\).}\label{tab:vertex}
\centering
\small
\renewcommand{\arraystretch}{1.1}
\begin{tabular}{@{}c*{3}{>{$}c<{$}}@{}}
\toprule
Fixed coordinate & \text{Columns of }\bm A & \bm A\bm\mu(0,0) & 24\bm A\bm s\\
\midrule
1 & \bm w_2,\bm w_3 &(-2/3,-1/3)&(-3,-2)\\
2 & \bm w_1,\bm w_3 &(1/3,-1/3)&(-3,-2)\\
3 & \bm w_1,\bm w_2 &(1/3,2/3)&(3,2)\\
\bottomrule
\end{tabular}
\end{table}
For example, the first row of Table~\ref{tab:vertex} uses
\((\bm w_2+2\bm w_3)/3\) and \(\bm w_2+3\bm w_3\).
The means differ only by integer lattice vectors, and opposite
offsets merely exchange the two translates. The sectors thus
give two full families parallel to \(\bm w_1\).

At a face center or cube edge midpoint \(\theta=\pi/2\).
The last three corner columns of Table~\ref{tab:patches} give
\(\mu_1=1/2\pm s_1\) and \(\mu_2=1/2\mp s_2\), with linked signs.
Adding and subtracting \(\bm s\) gives one point at height fraction
\(1/2\) and the other at horizontal fraction \(1/2\).
Neither point has both fractions equal to \(1/2\), since both
offsets are nonzero and at most \(1/8\) in absolute value.
This remains true after interchanging or reversing the axes to
use common axes along the four quadrant boundaries.
By Lemma~\ref{edge}, the inward horizontal fractions on
opposite sides of a vertical half-axis are
complementary in pairs. Removing \(1/2\) on each side leaves
\(b,1-b\). Thus at each half-integer height, in units of \(d\),
the positions \(n+b,-n-1+b\), \(n\ge0\), form a complete row.
Exchanging the coordinates gives complete vertical rows at the
half-integer horizontal positions. These two families account for
every point. This proves (i).

\par\medskip\noindent\textbf{(ii) Convergence to two lattice translates in an open cone.}
Take \(L=N^{1/24}\) in part~\textup{(i)}. We now work in just one
block for each \(N\). We will choose a subsequence on which the same
two integer directions give arbitrarily many rows and columns.

\par\smallskip\noindent\textbf{Step 1. Find consecutive rows with equal layer counts.}\enspace
Choose one closed block whose
spherical image contains \(\bm z\), and a row containing its
parameter point. Starting there, go up or down in the direction
with more rows, including the starting row. There are at least
\(M/2\) rows in this direction. By \eqref{layer-counts} in
Step~4 of Algorithm~\ref{alg:patch}, their pairs of counts
have the form
\[
 (q+1,q+1),\ldots,(q+1,q+1),\quad(q+1,q),\quad
 (q,q),\ldots,(q,q)
\]
or the reverse, with the middle row and either group possibly absent.
By Lemma~\ref{counts}(i), \(M\ge N^{1/6}/20\). After passing to
a subsequence and skipping a bounded number of rows, we can select
a run of consecutive rows whose length tends to infinity and whose
layers all have the same count. Indeed, if the first
group has unbounded length, take a subsequence on which it grows
to infinity. Otherwise skip that bounded group and the possible
unequal row. The remaining group grows to infinity.

\par\smallskip\noindent\textbf{Step 2. Choose a starting point and two fixed directions.}\enspace
In the lower layer of the first selected row take the point whose
horizontal coordinate is closest to that of the center \(\bm z\)
in this patch. By \eqref{row:lower} their horizontal distance is
at most one spacing. The vertical distance is at most a bounded
number of row heights. By Lemma~\ref{counts} and the bounded
derivatives of \(F\), this point has bounded tangent coordinates.
From its column go left or right, choosing the longer direction.
The number of available columns tends to infinity by \eqref{blockcounts}.
Pass to a subsequence on which both directions, denoted by
\(\epsilon_1,\epsilon_2\in\{-1,1\}\), and the patch are fixed.
Positive signs mean right and up, respectively.

\par\smallskip\noindent\textbf{Step 3. Express the two layers as translates of one lattice.}\enspace
For each fixed pair of nonnegative integers \(m,n\), move \(m\)
columns and \(n\) rows in these directions. Both layers are available
for large \(N\) and their points have bounded tangent coordinates,
since the horizontal spacing and the height are constant throughout
these rows by \eqref{height}. They are therefore among the pairs
compared in part~\textup{(i)} for large \(N\), since
\(L=N^{1/24}\) tends to infinity. Let \(\bm h_N\) be the planar point in \eqref{phase}
for the starting lower point and \(\bm A_N=[\bm u\ \bm v]\) the
matrix for this block. Subtracting the starting position in
\eqref{phase} gives the following two planar positions exactly.
\[
 \bm h_N+\bm A_N\binom{\epsilon_1m}{\epsilon_2 n},\qquad
 \bm h_N+\bm A_N\left(\binom{\epsilon_1m}{\epsilon_2 n}+2\bm s\right).
\]
Indeed, the term \(q_h^\pm(x_*-x_0)/\ell\) is identical at all
these positions, whether the common count is \(q\) or \(q+1\).
Changing the layer from lower to upper changes the two fractions by
\((\mu_1+s_1,\mu_2+s_2)^T-(\mu_1-s_1,\mu_2-s_2)^T=2\bm s\).

\par\smallskip\noindent\textbf{Step 4. Pass to a subsequence and verify convergence in the cone.}\enspace
By \eqref{rowcomparison} the starting positions \(\bm h_N\) are
bounded. The columns of \(\bm A_N\) are bounded and
\(|\det\bm A_N|=8\pi\). By boundedness in finite dimensions, pass to one subsequence with
\(\lim_{j\to\infty}\bm h_{N_j}=\bm h\) and
\(\lim_{j\to\infty}\bm A_{N_j}=\bm A\). The limiting matrix
satisfies the length and angle conditions in \eqref{pair}. Take
\[
 U=\bm h+\bm A\{(u_1,u_2)^T:\epsilon_1u_1>1,\ \epsilon_2u_2>1\}.
\]
This is an open cone with vertex \(\bm h+\bm A(\epsilon_1,\epsilon_2)^T\).
For \(\bm p\in(\bm h+\Lambda)\cap U\), the coordinates of
\(\bm A^{-1}(\bm p-\bm h)\) are integers or integers shifted by
\(2\bm s\). Multiplying each coordinate by its chosen sign gives
a number greater than one. Since \(|2s_i|\le1/4\) for \(i=1,2\), the underlying
integers have those same signs. They can therefore be written as
\(\epsilon_1m,\epsilon_2 n\) with \(m,n\ge0\).
For these fixed indices the corresponding planar point converges
to \(\bm p\). Its distance from the actual tangent coordinate is at
most \(CLN^{-1/6}=CN^{-1/8}\) by \eqref{rowcomparison}.
In fact, writing \(\bm v_{i_j}^{(N_j)}\) for this planar point
and \(\bm u_{i_j}^{(N_j)}\) for the corresponding node coordinate, we have
\[
 0\le\min_{1\le i\le N_j}\eu{\bm u_i^{(N_j)}-\bm p}
 \le C N_j^{-1/8}+\eu{\bm v_{i_j}^{(N_j)}-\bm p}.
\]
Both terms on the right tend to zero. We chose the subsequence before
choosing \(\bm p\). Thus \eqref{conelimit} holds along the same
subsequence for every \(\bm p\in(\bm h+\Lambda)\cap U\).
This proves \textup{(ii)}.
\end{proof}

\subsection{Weighted counts for the two lists}\label{masssec}
Use the two lists from Lemma~\ref{geometry}(i) and, for \(R\ge1\),
set \(W(\bm u)=(1+\eu{\bm u}/R)^{-4}\).
The two lists satisfy
\begin{equation}\label{massall}
 \sum_{i=1}^{N} W(\bm u_i)+\sum_{i=1}^{\infty}W(\bm v_i)\le C R^2 .
\end{equation}
Indeed, a disk of radius \(s\ge1\) about zero contains at most \(Cs^2\) entries of either list. For the nodes
use Lemma~\ref{capcount}. For each family in \eqref{rowfamily}, the
two spacings are bounded below, so at most \(Cs\) rows meet the disk
and each contributes at most \(Cs\) points. On
\(kR\le\eu{\bm u}<(k+1)R\) the weight is at most \((k+1)^{-4}\).
Summing \(C R^2(k+1)^{-2}\) over integers \(k\ge0\) proves \eqref{massall}.

\section{Proof of Lemma~\ref{weighted}}\label{app:weighted}
A single convolution formula will control both the oscillation
and the weighted maximum of the gradient.

\subsection{Fourier inversion and summation}
For \(k=1,2\), a smooth function \(f:\R^k\to\C\) is a \emph{Schwartz
function} if for every iterated partial derivative \(D\), including
the identity,
\[
 \sup_{\bm u\in\R^k}(1+\eu{\bm u})^j |Df(\bm u)|<\infty
 \qquad\forall\,j=0,1,\ldots .
\]
We write \(\partial_j\) for differentiation in coordinate \(j\).
The domain determines the dimension of the Fourier transform.
With \(\mathrm i^2=-1\), our convention is
\[
 \FT{f}(\bm\xi)=\int_{\R^k}f(\bm u)
                 e^{-\mathrm i\ip{\bm u}{\bm\xi}}\dd\bm u .
\]
In dimension one the inner product is ordinary multiplication.
The square brackets enclose the entire function being transformed.
The parentheses after them specify the frequency at which we evaluate
the transform. For
a vector field \(\bm H=(H_1,\ldots,H_m)^T\) with Schwartz components,
\[
 \FT{\bm H}(\bm\xi)
 =\bigl(\FT{H_1}(\bm\xi),\ldots,\FT{H_m}(\bm\xi)\bigr)^T .
\]
A scalar function or vector field has \emph{bandwidth at most}
\(b\ge0\) if its transform vanishes whenever \(\eu{\bm\xi}>b\).
Linearity gives the larger of two bandwidth bounds for a sum.

\begin{lemma}\label{summation}
Let \(f,g\) be Schwartz functions on \(\R^k\). The following
statements hold.
\begin{enumerate}
\item The function \(\FT{f}\) is Schwartz and
\[
 f(\bm u)=(2\pi)^{-k}\int_{\R^k}
 \FT{f}(\bm\xi)e^{\mathrm i\ip{\bm u}{\bm\xi}}\dd\bm\xi .
\]
\item If \(f,g\) have bandwidth bounds \(b_1,b_2\), then \(fg\)
has bandwidth bound \(b_1+b_2\).
\item For every invertible \(\bm A\in\R^{k\times k}\) and every
\(\bm h,\bm\zeta\in\R^k\),
\begin{equation}\label{poisson}
 |\det\bm A|\sum_{\bm p\in\bm h+\bm A\Z^k}
 e^{-\mathrm i\ip{\bm\zeta}{\bm p}} f(\bm p)
 =\sum_{\bm\xi\in 2\pi(\bm A^{-1})^T\Z^k}
 e^{\mathrm i\ip{\bm h}{\bm\xi}}\FT{f}(\bm\zeta+\bm\xi).
\end{equation}
\end{enumerate}
\end{lemma}
\begin{proof}
Parts (i) and (ii) are Fourier inversion and the product rule for
Schwartz functions~\cite[Section~2]{VTO2022}. The frequency there is
\(\bm\xi/(2\pi)\) in our notation. In particular,
\[
 \FT{fg}(\bm\xi)=(2\pi)^{-k}\int_{\R^k}
 \FT{f}(\bm v)\FT{g}(\bm\xi-\bm v)\dd\bm v ,
\]
whose integrand vanishes for \(\eu{\bm\xi}>b_1+b_2\).
Part (iii) is the shifted Poisson formula of Cohn and
Elkies~\cite[p.~693, (2.1)]{CohnElkies2003} applied to the real and
imaginary parts of \(e^{-\mathrm i\ip{\bm\zeta}{\bm u}} f(\bm u)\).
Both are Schwartz. Cohn and Elkies use a positive exponent, so
a dual lattice point \(\bm t\in(\bm A^{-1})^T\Z^k\) corresponds to
\(\bm\xi=-2\pi\bm t\) in \eqref{poisson}.
\end{proof}

We record the kernel estimates used in Appendices~\ref{app:diff}
and~\ref{app:smooth}. The density \(\Phi\) of Section~\ref{integrate}
is smooth and compactly supported. Indeed, every derivative inside
the disk is the exponential times a rational function with at most
a pole at the boundary, and \(\lim_{a\to\infty}a^m e^{-a}=0\) for
every integer \(m\ge0\). Hence \(\Phi\) is Schwartz.
Its transform is real and radial by symmetry. Rotating \(\bm u\)
onto the first axis in the cosine integral and applying
Lemma~\ref{summation}(i) gives
\[
 K(\eu{\bm u})=\bigl(\FT{\Phi}(\bm u)\bigr)^2,\qquad
 \FT{\FT{\Phi}}(\bm\xi)=(2\pi)^2\Phi(-\bm\xi).
\]
Thus \(\FT{\Phi}\) has bandwidth at most one and the planar function
\(\bm u\mapsto K(\eu{\bm u})\) has bandwidth at most two by
Lemma~\ref{summation}(ii). Its restriction to the first axis is
\(K\), so \(K\) and \(K'\) are rapidly decreasing.
For \(|s|\le1\), \(\cos(sv_1)\ge1/2\) on the support of \(\Phi\),
hence \(K(s)\ge1/4\). Integrating over the cap of radius \(r\)
in \eqref{average} and using \eqref{cap}, we obtain
\begin{equation}\label{kernel-estimates}
 \begin{aligned}
 |K(s)|+|K'(s)|&\le C_m(1+|s|)^{-m}
        &&\forall\,s\in\R,\quad m=0,1,\ldots,\\
 c_r&\ge\tfrac14\sigma(B(\bm x,r))\ge r^2/(4\pi^2)
        &&\forall\,0<r\le1 .
 \end{aligned}
\end{equation}

\subsection{A plane wave representation}
We use elementary sphere integration to obtain the two Fourier
properties we need. For related estimates see
\cite{Johnsen2011,MarzoPridhnani2014}.
\begin{lemma}\label{reproduce}
Let \(H\in\Pi_m\) and \(g(\bm u)=H(E_{\bm z}(\bm u))\) in the
coordinates of Section~\ref{tan}. For every iterated partial
derivative \(D\), including the identity, the following hold.
\begin{enumerate}
\item If \(\psi\) is Schwartz of bandwidth at most \(b\), then
\(\psi Dg\) is Schwartz of bandwidth at most \(b+m/\sqrt N\).
\item A single Schwartz function \(\chi\), independent of all the
parameters, satisfies, whenever \(m/\sqrt N\le2\),
\begin{equation}\label{reproduction}
 Dg(\bm u)=\int_{\R^2}(D\chi)(\bm u-\bm v)g(\bm v)\dd\bm v .
\end{equation}
\end{enumerate}
\end{lemma}
\begin{proof}
Write \(\bm v'=(v_1,v_2)^T\) for the first two components of
\(\bm v\in\Sph\). For \(a>0\) polar integration about the direction
\((u_1,u_2,0)^T\) gives
\[
 \int_{\Sph} e^{\mathrm i a\ip{\bm u}{\bm v'}}\dd\sigma(\bm v)
 =\frac12\int_{-1}^1 e^{\mathrm i a s\eu{\bm u}}\dd s
 =\frac{\sin(a\eu{\bm u})}{a\eu{\bm u}},
\]
with value one at zero. Multiply by \(a\) and differentiate in \(a\)
to obtain the corresponding identity for the cosine. Combining
the two identities at \(a=N^{-1/2}\) gives
\[
 E_{\bm z}(\bm u)=\int_{\Sph}
 \big[(1+\mathrm i a\ip{\bm u}{\bm v'})\bm z+a\bm u\big]\,
 e^{\mathrm i a\ip{\bm u}{\bm v'}}\dd\sigma(\bm v),
\]
where the vector \(a\bm u\) lies in the tangent plane at \(\bm z\).

In each monomial of \(H\) use a separate integration variable for
each factor. The frequencies add. Thus \(g\) is a finite sum of
averages of terms \(p(\bm u)e^{\mathrm i\ip{\bm u}{\bm\xi}}\)
with \(p\) polynomial and \(\eu{\bm\xi}\le m/\sqrt N\).
Differentiation changes only the polynomial. Its coefficients are
bounded on the compact integration domain for fixed \(H,N,D\).
Multiplication by \(\psi\) therefore gives a Schwartz function.
The transform of each product is a linear combination of derivatives
of \(\FT{\psi}(\,\cdot-\bm\xi)\), by differentiating its integral
in the frequency variable. All vanish beyond the indicated radius,
and the rapid decay of \(\psi\) permits averaging. This proves (i).

For (ii) take \(\chi\) by Fourier inversion with
\[
 \FT{\chi}(\bm\xi)=\int_{\eu{\bm v}\le3}
                   4\Phi(2(\bm\xi-\bm v))\dd\bm v .
\]
This is smooth, vanishes for \(\eu{\bm\xi}>7/2\) and equals one
for \(\eu{\bm\xi}<5/2\), since the rescaled density has mass one
and radius \(1/2\). For such \(\bm\xi\), a change of variables gives
\[
 \int_{\R^2}\chi(\bm u-\bm v)e^{\mathrm i\ip{\bm v}{\bm\xi}}\dd\bm v
 =\FT{\chi}(\bm\xi)e^{\mathrm i\ip{\bm u}{\bm\xi}}
 =e^{\mathrm i\ip{\bm u}{\bm\xi}} .
\]
Differentiating in \(\bm\xi\) inserts any monomial in \(\bm v\) on
the left and the same monomial in \(\bm u\) on the right, up to
the same power of \(\mathrm i\). Average these identities and
differentiate in \(\bm u\) to obtain \eqref{reproduction}.
All these operations are justified by rapid decay of \(\chi\)
and its derivatives.
\end{proof}

\subsection{The weighted and local estimates}\label{pfweighted}
\begin{proof}[Proof of Lemma~\ref{weighted}]
\noindent\textbf{Step 1. Reproduce the spherical gradient.}\enspace
For fixed \(\bm z\) put \(\bm V(\bm u)=\grad P(E_{\bm z}(\bm u))\).
Each component of \(\grad P\) is the restriction of a polynomial
of degree at most \(t+1\), by the formula for tangential projection
in Section~\ref{reduction}. Hence \eqref{reproduction} applies to
\(\bm V\) componentwise. By shortest arcs and \eqref{maximum},
\[
 M_P(\bm z)=\sup_{\bm u\in\R^2}
               \frac{\eu{\bm V(\bm u)}}{(1+\eu{\bm u})^4}.
\]
Indeed every endpoint has a shortest representative, and every
other representative has at least the same length.

\par\smallskip\noindent\textbf{Step 2. Bound the variation on a cap.}\enspace
For \(\eu{\bm u}\le1\) we have
\(1+\eu{\bm v}\le2(1+\eu{\bm u-\bm v})\).
Using \eqref{reproduction} with \(D=\partial_j\) gives
\[
 \eu{\partial_j\bm V(\bm u)}
 \le 16M_P(\bm z)\int_{\R^2}|\partial_j\chi(\bm w)|
                     (1+\eu{\bm w})^4\dd\bm w
 \le C M_P(\bm z).
\]
If \(\dist(\bm x,\bm z)\le r/\sqrt N\), integrate along the segment
from zero to a shortest representative of \(\bm x\), of length at
most \(r\le1\). This gives \eqref{localosc}.

\par\smallskip\noindent\textbf{Step 3. Integrate the maximum.}\enspace
Now use \eqref{reproduction} with the identity. The inequalities
\[
 1+\eu{\bm v}\le(1+\eu{\bm u})(1+\eu{\bm u-\bm v}),\qquad
 |\chi(\bm w)|(1+\eu{\bm w})^4\le C
\]
give, after division by \((1+\eu{\bm u})^4\) and taking the supremum,
\[
 M_P(\bm z)\le C\int_{\R^2}
 \frac{\eu{\grad P(E_{\bm z}(\bm v))}}{(1+\eu{\bm v})^4}\dd\bm v .
\]
Average in \(\bm z\) using \eqref{radial-mean}. We obtain
\[
 \av{M_P}\le 2\pi C\|P\|\int_0^\infty s(1+s)^{-4}\dd s
 =(\pi C/3)\|P\|.
\]
We may take \(C_0=\max\{1,\pi C/3\}\).

\par\smallskip\noindent\textbf{Step 4. Sum on disjoint caps.}\enspace
By Lemma~\ref{capcount}, the caps \(B_i=B(\bm x_i,1/(60\sqrt N))\)
are disjoint for large \(N\). For \(\bm z\in B_i\) the triangle
inequality gives
\(1+\sqrt N\,\dist(\bm x,\bm z)\le 2(1+\sqrt N\,\dist(\bm x,\bm x_i))\).
Thus \(M_P(\bm x_i)\le16M_P(\bm z)\).
Since \(\sigma(B_i)\ge1/(3600\pi^2 N)\) by \eqref{cap},
integration on each cap and summation give the second bound in
\eqref{summax}.
\end{proof}

\section{Proof of Lemma~\ref{gradcontrol}}
\label{app:grad}
To prove \eqref{localgrad} by contradiction, we compare limits of
the nodes and of the normalized polynomials in the same tangent
coordinates.

\subsection{A rescaled difference}\label{limits}
For a nonconstant \(P\in\Pi_t\), the maximum in \eqref{maximum}
is positive. Use the normalized difference
\begin{equation}\label{common}
 f_N(\bm u)=\sqrt N\,\frac{P(E_{\bm z}(\bm u))-P(\bm z)}
                 {M_P(\bm z)} .
\end{equation}
At \(\bm u\ne0\) the radial and transverse derivatives of
\(E_{\bm z}\) in orthogonal unit directions are orthogonal, of lengths
\(1/\sqrt N\) and \(|\sin(\eu{\bm u}/\sqrt N)|/\eu{\bm u}\).
Indeed, differentiating along a radius varies the angle of the
great circle, while differentiating transversally varies only
\(\bm u/\eu{\bm u}\), at speed \(1/\eu{\bm u}\).
At zero the derivative is the tangent identification divided by
\(\sqrt N\). Thus the chain rule and \eqref{maximum} give
\begin{equation}\label{scaledder}
 \eu{\grad_{\R^2} f_N(\bm u)}
 \le\frac{\eu{\grad P(E_{\bm z}(\bm u))}}{M_P(\bm z)}
 \le (1+\eu{\bm u})^4 ,
\end{equation}
with equality in the first comparison at zero. Integrating from
zero gives \(|f_N(\bm u)|\le(1+\eu{\bm u})^5\).

For a scalar function \(g:\R^2\to\C\) and a differentiable function
\(f:\R^2\to\R\), define the vector field \(g\,\grad_{\R^2}f\) by
\[
 (g\,\grad_{\R^2}f)(\bm u)=
 \begin{pmatrix}
   g(\bm u)\,\partial_1 f(\bm u)\\
   g(\bm u)\,\partial_2 f(\bm u)
 \end{pmatrix}\in\C^2,\qquad \bm u=(u_1,u_2)^T\in\R^2 .
\]
Only \(f\) is differentiated. We take the Fourier transform of each
component separately.

\subsection{A sampling inequality for planar vector fields}

For a scalar function or vector field, write \(\|\cdot\|_{L^2}\) for
the square root of the integral over \(\R^2\) of its squared modulus
or squared Euclidean length. For two columns put
\(\det[\bm u,\bm v]=u_1v_2-u_2v_1\).

\begin{lemma}\label{frequency}
Fix \(0<b<\sqrt{\pi\sqrt3/4}\). Let \(\Gamma=\bm h+\Lambda\), with \(\bm h\in\R^2\) and \(\Lambda\)
as in \eqref{pair}. Every Schwartz field \(\bm H=(H_1,H_2)^T\) of
bandwidth at most \(b\) satisfies
\begin{equation}\label{rank}
 \|\bm H\|_{L^2}\le C\left(
 \Big(\sum_{\bm p\in\Gamma}\eu{\bm H(\bm p)}^2\Big)^{1/2}
 +\|\partial_1H_2-\partial_2H_1\|_{L^2}\right),
\end{equation}
where \(C\) depends only on \(b,\bm A,\bm s\).
\end{lemma}

\begin{proof}
Put \(\bm B=2\pi(\bm A^{-1})^T\). For \((x,y)\in[0,1]^2\), set
\[
 \bm\zeta=-\bm B(x,y)^T,\qquad
 \bm\xi_{mn}=\bm\zeta+\bm B(m,n)^T,\qquad (m,n)\in\Z^2 .
\]
Since \(\bm A^T\bm\xi_{mn}=2\pi(m-x,n-y)^T\) and both columns
of \(\bm A\) have length \(d\), the disk \(\eu{\bm\xi_{mn}}\le b\)
requires
\[
 \max\{|m-x|,|n-y|\}\le db/(2\pi)<1
\]
since \((2\pi/d)^2=(\pi/2)\sin\theta\ge\pi\sqrt3/4\). Hence only the four corners \((m,n)\in\{0,1\}^2\)
can occur. We sum over these corners below.

Let \(z_k=e^{4\pi\mathrm i s_k}\) for \(k=1,2\). For complex vectors
\(\bm w_{mn}\) that vanish at frequencies outside the disk, we claim
\[
 \sum_{m,n}\eu{\bm w_{mn}}^2\le C\left(
 \eu{\sum_{m,n}\bm w_{mn}}^2+
 \eu{\sum_{m,n}z_1^mz_2^n\bm w_{mn}}^2+
 \sum_{m,n}|\det[\bm\xi_{mn},\bm w_{mn}]|^2\right).
\]
It suffices to show that a zero right side forces all vectors to
vanish. Indeed, if the uniform estimate failed, one could normalize
the left side to one and let the expression in parentheses tend to
zero. Pass to a convergent subsequence of the bounded vectors and
parameters. Any limiting frequency strictly outside the disk is
eventually outside, so the limit still satisfies the support condition.
Vanishing of all four limiting vectors would contradict the normalization.

By Table~\ref{tab:patches}, \(24\bm s\) is \((1,3)^T,(-1,2)^T\) or
\((3,2)^T\). In each case the phases \(1,z_1,z_2,z_1z_2\) are distinct.
Thus one or two nonzero vectors cannot give two zero sums.
For three, subtracting the first sum times one phase from the second
makes the other two vectors proportional, and then so is the third.
A zero frequency would exclude every other corner by the strict
bound above. Hence the determinant conditions would make three
nonzero frequencies collinear, impossible for three corners under
an invertible affine map.

Suppose all four vectors are nonzero. Then \(0<x,y<1\). Put
\(p_x=x(1-x)\) and \(p_y=y(1-y)\). Both columns of \(\bm B\) have
length \(2\pi/(d\sin\theta)\), since each is perpendicular to one
column of \(\bm A\) and has inner product \(2\pi\) with the other.
Suppose \(p_x\ge2p_y\). Then \(p_y\le1/8\), so
\(r=\min(y,1-y)\le1/4\), since \(r(1-r)\ge r/2\).
Choose \(n\) with \(|n-y|=1-r\). Averaging over \(m=0,1\) with
weights \(1-x,x\) cancels the mixed term, since
\((1-x)(-x)+x(1-x)=0\). The average of \((m-x)^2\) is \(p_x\).
Using \(d^2\sin\theta=8\pi\) gives
\begin{equation}\label{four-corners}
 \begin{aligned}
 b^2&\ge(1-x)\eu{\bm\xi_{0n}}^2+x\eu{\bm\xi_{1n}}^2
 =\frac{\pi}{2\sin\theta}\bigl(p_x+(1-r)^2\bigr)\\
 &\ge\frac\pi2\bigl(2r(1-r)+(1-r)^2\bigr)
 =\frac\pi2(1-r^2)\ge\frac{15\pi}{32}>\frac{\pi\sqrt3}4 .
 \end{aligned}
\end{equation}
This contradicts \(b^2<\pi\sqrt3/4\). Exchanging the two coordinates
excludes \(p_y\ge2p_x\) as well. Thus \(1/2<p_x/p_y<2\).

Write \(\bm w_{mn}=c_{mn}\bm\xi_{mn}\) by the zero determinants.
Applying \(\bm B^{-1}\) to the two zero sums shows that both arrays
\[
 (c_{mn}),\qquad (z_1^mz_2^nc_{mn})
\]
satisfy \(\sum m a_{mn}=x\sum a_{mn}\) and
\(\sum n a_{mn}=y\sum a_{mn}\), where \(a_{mn}\) denotes an entry
of either array. Let their totals be \(S,T\), respectively, and set
\(X=1-x+xz_1\), \(Y=1-y+yz_2\). Summing first with one phase alone
and then cancelling the other phase in the second array gives
\[
 XS=\sum z_1^m c_{mn}=\overline Y T,\qquad
 YS=\sum z_2^n c_{mn}=\overline X T .
\]
Indeed \(z_1^m=1+m(z_1-1)\) and \(z_2^{-n}=1+n(\overline z_2-1)\),
and likewise with the indices exchanged. If \(S=T=0\), both arrays
have zero row sums. This forces \(c_{0n}+c_{1n}=c_{0n}+z_1c_{1n}=0\)
for both \(n\), a contradiction. The determinant of the two equations in \(S,T\) must vanish.
It equals \(|Y|^2-|X|^2\), which gives
\[
 1-4p_x\sin^2(2\pi s_1)=|X|^2=|Y|^2=1-4p_y\sin^2(2\pi s_2).
\]
For the three offsets listed above this makes \(p_x/p_y\) equal to
\(2/(2-\sqrt3),1/(2-\sqrt3)\) or \(1/2\), respectively, by
\(\sin^2(\pi/12)=(2-\sqrt3)/4\). None lies in \((1/2,2)\).
This proves the four-vector estimate.

Apply it to
\(\bm w_{mn}=e^{\mathrm i\ip{\bm h}{\bm B(m,n)^T}}
\FT{\bm H}(\bm\xi_{mn})\) and integrate over \([0,1]^2\) in \(x,y\).
For \(k=0,1\), put \(\Gamma_k=\bm h+2k\bm A\bm s+\bm A\Z^2\).
By \eqref{poisson} and \(\bm A^T\bm B=2\pi\bm I_2\),
\[
 \sum_{m,n}(z_1^mz_2^n)^k\bm w_{mn}
 =|\det\bm A|\sum_{\bm p\in\Gamma_k}
       e^{-\mathrm i\ip{\bm\zeta}{\bm p}}\bm H(\bm p).
\]
For two distinct points of \(\Gamma_k\) the difference is
\(\bm A\bm l\) with \(\bm l=(l_1,l_2)^T\in\Z^2\setminus\{\bm0\}\), so the
cross term integrates to zero by orthogonality of the exponentials
\(e^{2\pi\mathrm i(l_1x+l_2y)}\). Rapid decay permits termwise integration.
The integrated square of each sum is therefore
\(|\det\bm A|^2\sum_{\bm p\in\Gamma_k}\eu{\bm H(\bm p)}^2\).
The two translates are disjoint because \(2\bm s\notin\Z^2\).

As \(m,n\) range over \(\Z\), the frequency parallelograms tile the
plane up to their sides, with Jacobian \(|\det\bm B|\). The remaining
terms thus give the squared \(L^2\) norms of \(\FT{\bm H}\) and
\(\FT{\partial_1 H_2-\partial_2 H_1}\), divided by \(|\det\bm B|\).
Indeed, integration by parts gives the latter transform as
\(\mathrm i\det[\bm\xi,\FT{\bm H}(\bm\xi)]\).
For any Schwartz function \(g\) on \(\R^2\),
\(\|\FT{g}\|_{L^2}^2=(2\pi)^2\|g\|_{L^2}^2\), by substituting
the inversion formula of Lemma~\ref{summation}(i) for \(g\) in
\(\int g\overline g\) and exchanging the integrals. Applying this
identity componentwise and taking square roots proves \eqref{rank}.
\end{proof}

\subsection{Uniqueness from samples in an open cone}

\begin{lemma}\label{cone}
Let \(\Gamma=\bm h+\Lambda\) as in Lemma~\ref{frequency} and let
\(U\) be an open cone. Suppose a smooth field
\(\bm G=(G_1,G_2)^T:\R^2\to\R^2\) satisfies
\[
 \partial_1G_2=\partial_2G_1,\qquad
 \eu{\bm G(\bm u)}\le C(1+\eu{\bm u})^m
\]
for some integer \(m\ge0\). Fix \(0\le\beta<b<\sqrt{\pi\sqrt3/4}\).
Assume that for each \(a\ge0\) and every Schwartz function \(g\)
of bandwidth at most \(a\), the field \(g\bm G\) is Schwartz of
bandwidth at most \(\beta+a\). If \(\bm G\) vanishes on
\(\Gamma\cap U\), then \(\bm G(\bm0)=\bm0\).
\end{lemma}

\begin{proof}
Choose a unit vector \(\bm e\) strictly inside the interval of directions
of \(U\). For some \(r>0\) and all large \(R\) we have
\(B(R\bm e,rR)\subset U\). Indeed, if \(\bm v\) is the vertex,
choose \(r\) so that \(B(\bm v+\bm e,2r)\subset U\), dilate about
\(\bm v\) by \(R\), and use \(\eu{\bm v}<rR\).

To estimate \(\bm G(R\bm e)\), use the density \(\Phi\) of
Section~\ref{integrate}. By rapid decay choose \(D\ge1\) with
\(|\FT{\Phi}(\bm u)|\le1/2\) for \(\eu{\bm u}\ge Dr\). Set
\[
 \psi(\bm u)=\FT{\Phi}\bigl(D(\bm u-R\bm e)/R\bigr).
\]
Then \(\psi(R\bm e)=1\) and \(|\psi|\le1/2\) outside \(U\).
Since \(\Phi\) is a probability density on the unit disk, differentiating
its Fourier integral gives \(\eu{\grad_{\R^2}\psi}\le D/R\).
By Fourier inversion, translation and scaling, \(\psi\) is Schwartz
of bandwidth at most \(D/R\).

We need only a polynomial bound for the first power of \(\psi\).
For \(k=0,1,\ldots\), on \(kR\le\eu{\bm u}<(k+1)R\),
\[
 \eu{\psi(\bm u)\bm G(\bm u)}
 \le C(1+k)^{-m-3}\bigl((k+2)R\bigr)^m
 \le C'R^m(1+k)^{-3},
\]
since \(\eu{\bm u-R\bm e}/R\ge k-1\).
Both the area of each annulus and its sample count are at most \(C(k+1)^2R^2\).
For the count, subtracting the translation and applying \(\bm A^{-1}\)
reduces it to counting integer points in a square of side
\(C(k+1)R\). Squaring and summing gives
\[
 \|\psi\bm G\|_{L^2}
 +\Big(\sum_{\bm p\in\Gamma}\eu{\psi(\bm p)\bm G(\bm p)}^2\Big)^{1/2}
 \le C R^{m+1},
\]
because \(\sum_{k\ge0}(1+k)^{-4}<\infty\).

Let \(C_*\) be the constant in \eqref{rank}. Take
\[
 \delta=\min\{b-\beta,1/(4C_*)\},\qquad
 J=\lfloor\delta R/D\rfloor,\qquad \bm H=\psi^J\bm G .
\]
For large \(R\), \(J\ge2\). Lemma~\ref{summation}(ii) and the
assumption on products give bandwidth at most
\(\beta+JD/R\le b\) for \(\bm H\).
The samples in \(U\) vanish, and outside \(U\) the last \(J-1\)
factors have modulus at most \(1/2\). Thus the sample term in
\eqref{rank} is at most \(C2^{1-J}R^{m+1}\).
For the derivative term use \(\partial_1G_2=\partial_2G_1\) to obtain
\[
 |\partial_1H_2-\partial_2H_1|
 =J|\psi|^{J-1}|\det[\grad_{\R^2}\psi,\bm G]|
 \le\delta\bigl(2\eu{\bm H}+2^{2-J}\eu{\psi\bm G}\bigr).
\]
Indeed, where \(|\psi|\ge1/2\) we have \(|\psi|^{J-1}\le2|\psi|^J\),
and elsewhere \(|\psi|^{J-1}\le2^{2-J}|\psi|\). Hence \eqref{rank}
gives
\[
 \|\bm H\|_{L^2}\le C2^{-J}R^{m+1}+\tfrac12\|\bm H\|_{L^2}.
\]
Subtract the last term. Fourier inversion and Cauchy--Schwarz on
the frequency disk give, for some \(\gamma>0\),
\begin{equation}\label{ray-decay}
 \eu{\bm G(R\bm e)}=\eu{\bm H(R\bm e)}
 \le \frac{\sqrt{\pi b^2}}{2\pi}\|\bm H\|_{L^2}
 \le C2^{-J}R^{m+1}\le C'e^{-\gamma R},
\end{equation}
since \(J\ge\delta R/D-1\).

To use the decay on both halves of a line, put
\[
 \bm V(s)=\FT{\Phi}(s\bm e)\bm G(s\bm e),\qquad
 g_0(s)=\ip{\bm V(s)}{\bm V(-s)},\qquad s\in\R .
\]
The field \(\bm V\) is the restriction of the Schwartz field
\(\bm W(\bm u)=\FT{\Phi}(\bm u)\bm G(\bm u)\) of bandwidth at most \(1+\beta\).
Inverting in coordinates along \(\bm e\) and a perpendicular unit
vector \(\bm e^\perp\) gives
\[
 \FT{\bm V}(\tau)=\frac1{2\pi}\int_\R
 \FT{\bm W}(\tau\bm e+v\bm e^\perp)\dd v .
\]
Indeed, one-dimensional inversion of the right side gives
\(\bm W(s\bm e)\). Thus \(\bm V\) has bandwidth at most \(1+\beta\),
as does its reflection. By Lemma~\ref{summation}(ii), \(g_0\) has
bandwidth at most \(2(1+\beta)\).

The field \(\bm V\) is real since \(\Phi\) is even, so \(g_0\) is even. By \eqref{ray-decay} and boundedness of
\(\bm V\), we have \(|g_0(s)|\le C e^{-\gamma |s|}\) on \(\R\).
Consequently \(\FT{g_0}\) is real analytic. In fact, for every real
\(\tau\) and \(|a|<\gamma\), the power series for \(e^{-\mathrm i as}\)
can be integrated termwise against \(g_0(s)e^{-\mathrm i\tau s}\),
since the absolute sum is bounded by \(C e^{-(\gamma-|a|)|s|}\).
The resulting Taylor series gives \(\FT{g_0}(\tau+a)\).
As this transform vanishes on \((2(1+\beta),\infty)\), the identity
theorem gives \(\FT{g_0}=0\) everywhere. Inversion yields
\(0=g_0(0)=\eu{\bm G(\bm0)}^2\), as required.
\end{proof}

\subsection{The pointwise gradient bound}\label{pointwise-proof}
We use the same limit function at the origin and at every sample in the cone.

\begin{proof}[Proof of Lemma~\ref{gradcontrol}]
Suppose that \eqref{localgrad} fails for every choice of \(T,L\).
We will obtain a nonzero gradient at the origin and then use
Lemma~\ref{cone} to show that it must vanish there.

\par\smallskip\noindent\textbf{Step 1. Rescale the counterexamples and take a common subsequence.}\enspace
For each positive integer \(j\), take \(T=L=j\) and choose a
counterexample with \(t_j>j\), \(N_j\ge ct_j^2\), polynomial
\(P_j\), center \(\bm z_j\) and nodes \(\bm x_{i,j}\).
The gradient at the center is nonzero, so we may divide \(P_j\)
by \(M_{P_j}(\bm z_j)\) without changing the strict reverse inequality.
Keep the same name for the normalized polynomial. We now have
\(M_{P_j}(\bm z_j)=1\) and \(\eu{\grad P_j(\bm z_j)}\le1\).
Dropping one nonnegative term at a time from the right side of
the reversed inequality gives
\begin{equation}\label{bad-samples}
 \begin{aligned}
  \eu{\grad P_j(\bm z_j)}&>1/(2C_0),\\
  \max_{\dist(\bm x_{i,j},\bm z_j)\le j/\sqrt{N_j}}
   \eu{\grad P_j(\bm x_{i,j})}&<1/j .
 \end{aligned}
\end{equation}
Choose orthonormal axes at \(\bm z_j\). In these axes let \(f_j\)
be the function in \eqref{common} with \(N=N_j\), \(P=P_j\), and put
\[
 E_{\bm z_j}(\bm u_{i,j})=\bm x_{i,j},\qquad
 \eu{\bm u_{i,j}}=\sqrt{N_j}\,\dist(\bm x_{i,j},\bm z_j).
\]
At the antipode take any tangent coordinate of length \(\pi\sqrt{N_j}\).

By Lemma~\ref{geometry}(ii), pass to a subsequence for which
\eqref{conelimit} holds with fixed \(\Gamma=\bm h+\Lambda\) and
\(U\). The radius \(j\) in \eqref{bad-samples} still tends to infinity.

\par\smallskip\noindent\textbf{Step 2. Obtain a limiting gradient nonzero at the origin.}\enspace
On each fixed disk \eqref{scaledder} and the bound on \(f_j\) give
uniform boundedness and a common Lipschitz bound. Arzel\`a--Ascoli
on the disks of integer radius and a diagonal subsequence give
locally uniform convergence to \(f\), with
\(|f(\bm u)|\le(1+\eu{\bm u})^5\). For each iterated derivative \(D\),
including the identity, \eqref{reproduction} gives
\[
 \lim_{j\to\infty} D f_j(\bm u)
 =\int_{\R^2}(D\chi)(\bm u-\bm v) f(\bm v)\dd\bm v .
\]
Indeed \(t_j/\sqrt{N_j}\le1/\sqrt c<2\). For \(\eu{\bm u}\le L\)
the integrands are bounded by \(C_{D,L}(1+\eu{\bm v})^{-4}\), by rapid
decay and the common growth bound. Cutting off the tail and using
uniform convergence on the remaining disk proves locally uniform
convergence of the integrals. Taking the identity first and
differentiating under the integral identifies the right side with
\(Df\). Moreover \(|Df(\bm u)|\le C_D(1+\eu{\bm u})^5\) by
\(1+\eu{\bm v}\le(1+\eu{\bm u})(1+\eu{\bm u-\bm v})\).
Consequently \(\bm G=\grad_{\R^2}f\) is smooth and satisfies
\[
 \partial_1G_2=\partial_2G_1,\qquad
 \eu{\bm G(\bm u)}\le(1+\eu{\bm u})^4,\qquad
 \eu{\bm G(\bm0)}\ge1/(2C_0)
\]
by \eqref{bad-samples} and equality at zero in \eqref{scaledder}.

\par\smallskip\noindent\textbf{Step 3. Pass the frequency bound to the limit.}\enspace
Let \(g\) be Schwartz of bandwidth at most \(a\).
The derivative bounds for \(f\) show that \(g\bm G\) is Schwartz.
Lemma~\ref{reproduce}(i) bounds the bandwidth of
\(g\,\grad_{\R^2}f_j\) by \(a+1/\sqrt c\). Its Fourier integral
converges at each frequency to that of \(g\bm G\) by dominated
convergence with majorant \(|g(\bm u)|(1+\eu{\bm u})^4\).
The same bandwidth bound therefore holds for \(g\bm G\).

\par\smallskip\noindent\textbf{Step 4. Use the limiting samples in the cone.}\enspace
For any fixed \(\bm p\in\Gamma\cap U\), choose a nearest
\(\bm u_{i_j,j}\) to \(\bm p\). By \eqref{conelimit} these coordinates
converge to \(\bm p\), so eventually \(\eu{\bm u_{i_j,j}}<j\).
Equations \eqref{scaledder} and \eqref{bad-samples} then give
\[
 \eu{\grad_{\R^2} f_j(\bm u_{i_j,j})}
 \le\eu{\grad P_j(\bm x_{i_j,j})}<1/j .
\]
Local uniform convergence gives \(\bm G(\bm p)=\bm0\). The subsequence
was fixed independently of \(\bm p\). Apply Lemma~\ref{cone} with
\(\beta=1/\sqrt c\) and any \(b\) strictly between \(\beta\)
and \(\sqrt{\pi\sqrt3/4}\). It gives \(\bm G(\bm0)=\bm0\),
contradicting Step~2.
\end{proof}

\section{Proof of Lemma~\ref{difference}}
\label{app:diff}
\subsection{Summing on complete rows}
\begin{lemma}\label{scalar}
Take two families of rows of the form \eqref{rowfamily}, each with
\(d^2\sin\theta=8\pi\) and \(\pi/2\le\theta\le2\pi/3\).
The families may use different orthonormal axes.
For every Schwartz function \(f\) on \(\R^2\) with bandwidth strictly
less than \(\sqrt{\pi\sqrt3/4}\), summing over both families with
multiplicities gives
\begin{equation}\label{exact}
 \sum_{\bm p} f(\bm p)=\frac1{4\pi}\int_{\R^2}f(\bm u)\dd\bm u .
\end{equation}
\end{lemma}
\begin{proof}
Orthogonal changes of axes and translations preserve bandwidth by a change
of variables in the transform. Both reciprocal spacings exceed the
bandwidth by \eqref{period}.
The row count in Section~\ref{masssec} bounds the number of points
in a disk of radius \(s\ge1\) by \(Cs^2\), uniformly over all shifts.
Since \(|f(\bm u)|\le C_f(1+\eu{\bm u})^{-4}\), the series converges
absolutely by the same annulus estimate as in \eqref{massall} with
\(R=1\). We may thus sum by rows.

In each family, apply Lemma~\ref{summation}(i) in the second coordinate to obtain
\[
 \int_{\R} f(x,y)e^{-\mathrm i x\xi}\dd x
   =\frac1{2\pi}\int_{\R}\FT{f}(\xi,\eta)e^{\mathrm i y\eta}\dd\eta .
\]
The right side vanishes whenever \(|\xi|\) exceeds the bandwidth of \(f\).
Apply \eqref{poisson} of Lemma~\ref{summation}(iii) in dimension
one with \(\zeta=0\). For each fixed \(y\), only the zero frequency
survives at spacing \(d\), so the row sum is
\(d^{-1}\int_\R f(x,y)\dd x\) for every horizontal shift.
Integration of the Schwartz bounds in \(x\) shows that the result is Schwartz in \(y\). Its transform is \(d^{-1}\FT{f}(0,\cdot)\), so the same
argument at spacing \(d\sin\theta\) gives the integral divided by
\(d^2\sin\theta=8\pi\). The two families give \eqref{exact}.
\end{proof}

\subsection{Comparison on a growing disk}\label{pfdifference}
\begin{proof}[Proof of Lemma~\ref{difference}]
For constant \(P\), \eqref{average} gives \(Q=P\). Suppose \(P\) is
nonconstant. We first work at a fixed center \(\bm z\in\Sph\).
All bounds below are uniform in \(\bm z\).

\par\smallskip\noindent\textbf{Step 1. Apply exact summation to the localized polynomial difference.}\enspace
Use the tangent coordinates of Section~\ref{tan} and set
\[
 R=N^{1/48},\qquad r=R/\sqrt N,\qquad L=R^2=N^{1/24}.
\]
Multiply the normalized difference in \eqref{common} by the planar kernel,
\[
 H(\bm u)=K(\eu{\bm u}/R) f_N(\bm u),\qquad
 f_N(\bm u)=\frac{\sqrt N}{M_P(\bm z)}
             \big(P(E_{\bm z}(\bm u))-P(\bm z)\big).
\]
The calculation following Lemma~\ref{summation} gives bandwidth
at most two for \(\bm u\mapsto K(\eu{\bm u})\). Scaling its argument
by \(1/R\) divides this bound by \(R\).
The polynomial \(\sqrt N(P-P(\bm z))/M_P(\bm z)\) has degree at most
\(t\). Lemma~\ref{reproduce}(i), with the identity derivative,
therefore makes \(H\) a Schwartz function of bandwidth at most
\(t/\sqrt N+2/R\). Since \(N\ge ct^2\) we have
\(R\ge(\sqrt c\,t)^{1/24}\). Choose \(T\ge2\) so large that
\[
 \frac{t}{\sqrt N}+\frac2R
 \le\frac1{\sqrt c}+\frac2{(\sqrt c\,T)^{1/24}}
 <\sqrt{\pi\sqrt3/4}\qquad\forall\,t>T .
\]
This is possible because \(c>4/(\pi\sqrt3)\).
Increase \(T\) so Lemmas~\ref{weighted}, \ref{capcount} and
\ref{geometry}(i) apply, using \((t+1)/\sqrt N\le4/(3\sqrt c)<2\).
For the two families of rows supplied by Lemma~\ref{geometry}(i)
at radius \(L\), the spacings satisfy \eqref{rowfamily} and
\eqref{period}. Thus Lemma~\ref{scalar} gives the exact identity
\[
 \sum_{i=1}^{\infty}H(\bm v_i)
 =\frac1{4\pi}\int_{\R^2}H(\bm u)\dd\bm u .
\]
For the comparison write \(v=1+\eu{\bm u}/R\) and
\(W(\bm u)=v^{-4}\) as in \eqref{massall}.
By \eqref{scaledder} and \(1+\eu{\bm u}\le Rv\),
\(|f_N|\le R^5v^5\) and \(\eu{\grad_{\R^2} f_N}\le R^4v^4\).
Equation~\eqref{kernel-estimates} bounds the kernel by \(Cv^{-16}\)
and its gradient by \(CR^{-1}v^{-16}\).
The product rule then gives
\[
 |H(\bm u)|\le CR^5v^{-11},\qquad
 \eu{\grad_{\R^2}H(\bm u)}\le CR^4v^{-11}.
\]

\par\smallskip\noindent\textbf{Step 2. Replace the complete rows by the rescaled nodes.}\enspace
For this fixed center use the order in \eqref{rowcomparison},
reordering the nodes together with their tangent coordinates.
For each of the first \(k\) pairs, since \(L=R^2\) and \(N=R^{48}\),
\[
 \eu{\bm u_i-\bm v_i}\le CR^2N^{-1/6}=CR^{-6}.
\]
Along the joining segment \(1+\eu{\bm u}/R\) differs from its
value at \(\bm u_i\) by at most \(CR^{-7}\), so it is at least half
that value for large \(T\). Integrating the derivative bound from
Step~1 over the segment gives
\[
 |H(\bm u_i)-H(\bm v_i)|\le CR^{-6}R^4W(\bm u_i)=CR^{-2}W(\bm u_i).
\]
Every remaining term in either sum has \(\eu{\bm u}>L=R^2\).
There \(v\ge R\), so
\[
 |H(\bm u)|\le CR^5v^{-7}W(\bm u)\le CR^{-2}W(\bm u).
\]
Subtract the first \(k\) terms in pairs and bound the two tails
separately. By \eqref{massall},
\[
 \left|\sum_{i=1}^N H(\bm u_i)-\sum_{i=1}^{\infty}H(\bm v_i)\right|
 \le CR^{-2}\left(\sum_{i=1}^N W(\bm u_i)+
 \sum_{i=1}^{\infty}W(\bm v_i)\right)\le C' .
\]
By Step~1 we may replace the second sum by the planar integral
\((4\pi)^{-1}\int_{\R^2}H(\bm u)\dd\bm u\) without changing the bound.

\par\smallskip\noindent\textbf{Step 3. Restore the original scale.}\enspace
Multiply the comparison by \(M_P(\bm z)/\sqrt N\). Since
\(\eu{\bm u_i}/R=\dist(\bm x_i,\bm z)/r\), the result is
\begin{equation}\label{localdiff}
\begin{aligned}
 & \left|\sum_i K(\dist(\bm x_i,\bm z)/r)\big(P(\bm x_i)-P(\bm z)\big)-\frac1{4\pi}\int_{\R^2}K(\eu{\bm u}/R)
           \big(P(E_{\bm z}(\bm u))-P(\bm z)\big)\dd\bm u \right|\\
 &\le\frac{C M_P(\bm z)}{\sqrt N}.
 \end{aligned}
\end{equation}

\par\smallskip\noindent\textbf{Step 4. Cancel the planar integral by averaging over the center.}\enspace
Integrate the signed difference in \eqref{localdiff} in \(\bm z\).
The planar term has mean zero. Indeed, by \eqref{radial-mean}
with \(w(s)=K(s/R)\), the two terms in parentheses give the
same integral \(2\pi(\av P)\int_0^\infty K(s/R)s\dd s\)
against the radial weight and \(\dd\sigma(\bm z)\).
All integrals are absolutely convergent by rapid decay.
The \(i\)-th summand has integral \(c_r(P(\bm x_i)-Q(\bm x_i))\)
by \eqref{average}. The integral triangle inequality gives
\[
 c_r\left|\sum_i(P-Q)(\bm x_i)\right|
 \le\frac C{\sqrt N}\av{M_P}.
\]
Divide by \(Nc_r\). Since \(\av{(P-Q)}=0\), \eqref{summax} and
\(Nc_r\ge R^2/(4\pi^2)\) from \eqref{kernel-estimates} give
\[
 \left|\frac1N\sum_i(P-Q)(\bm x_i)-\av{(P-Q)}\right|
 \le\frac{C}{\sqrt N R^2}\|P\|
 = C N^{-13/24}\|P\| .
\]
This proves \eqref{high}.
\end{proof}

\section{Proof of Lemma~\ref{smooth}}\label{app:smooth}

Write \(U(\bm p)=Q(F(\bm p))\) on each patch, where \(\bm p=(x,y)^T\).
We use \(\grad_{\R^2} U=(\partial_x U,\partial_y U)^T\) and write \(\int_B U\)
for \(\int_B U(\bm p)\dd\bm p\) in the parameter square.
Sums over \(B\) include all \(24\) patches.

\begin{lemma}\label{cl:smoothgrad}
Let \(P\in\Pi_t\), \(0<r\le1\) and take \(Q\) from \eqref{average}.
On each patch put
\[
 A(\bm p)=r^{-2}\int_{\Sph}
 \left(1+\frac{\dist(F(\bm p),\bm z)}r\right)^{-8}
 \eu{\grad P(\bm z)}\dd\sigma(\bm z).
\]
Then \(U\) is continuously differentiable and
\(\sum_B\int_B A\le C\|P\|\).
For fixed \(L\ge1\) and \(\bm p,\bm q\) in one patch with
\(h=\eu{\bm q-\bm p}\le Lr\),
\begin{equation}\label{eq:patchgrad}
 \eu{\grad_{\R^2} U(\bm p)}\le C A(\bm p),\qquad
 \eu{\grad_{\R^2} U(\bm q)-\grad_{\R^2} U(\bm p)}\le C_L(h/r)A(\bm p).
\end{equation}
\end{lemma}
\begin{proof}
By \eqref{area}, \(J\ge3^{-3/2}\), so the sum of the integrals
in parameter coordinates is bounded by a constant times the
integral on the sphere. For each fixed \(\bm z\), polar integration
about \(\bm z\) gives
\[
 \frac1{2r^2}\int_0^\pi (1+s/r)^{-8}\sin s\dd s
 \le \frac12\int_0^\infty u(1+u)^{-8}\dd u<\infty .
\]
Integrating next in \(\bm z\) proves the bound on \(\sum_B\int_B A\).

For \(j=x,y\), write \(\bm x=F(\bm p)\), \(F_j=\partial_j F(\bm p)\).
Rotate the plane spanned by \(\bm x,F_j\) from \(\bm x\) towards \(F_j\)
through angle \(s\eu{F_j}\), fixing the perpendicular line.
Denote this rotation by \(\mathcal R_s\).
Since \(\bm x\) is a unit vector perpendicular to \(F_j\),
\[
 \mathcal R'_0\bm z=\ip{\bm x}{\bm z}F_j-\ip{F_j}{\bm z}\bm x.
\]
In particular \(\mathcal R_s\bm x=F(\bm p+s\bm e_j)+O(s^2)\),
where \(\bm e_j\) is the corresponding coordinate vector.
For fixed \(P,r\), \(Q\) is Lipschitz by \eqref{average}, boundedness
of \(K'\) and the triangle inequality for distance. Thus replacing
\(F(\bm p+s\bm e_j)\) by \(\mathcal R_s\bm x\) changes its value under
\(Q\) by \(O_{P,r}(s^2)\), since an arc is at most
\(\pi/2\) times its chord. In \(Q(\mathcal R_s\bm x)\) rotate the
integration variable by the same angle. Only \(P(\mathcal R_s\bm z)\)
now depends on \(s\), with uniformly bounded derivative. Hence
\[
 \partial_j U(\bm p)=\frac1{c_r}\int_{\Sph}K(\dist(\bm x,\bm z)/r)
 \ip{\grad P(\bm z)}{\ip{\bm x}{\bm z}F_j-\ip{F_j}{\bm z}\bm x}\dd\sigma(\bm z).
\]
This formula is continuous even at the edges of the square.

The vector paired with \(\grad P\) has bounded length and changes
by at most \(Ch\) from \(\bm p\) to \(\bm q\), since the first two
derivatives of \(F\) are bounded. The two kernel arguments \(a,b\),
taken in that order, satisfy \(|a-b|\le Ch/r\) by the length of
the image of the segment. For \(v\) between them,
\(1+a\le(1+CL)(1+v)\). Equation~\eqref{kernel-estimates} and the mean value theorem give
\[
 |K(a)|\le C(1+a)^{-8},\qquad
 |K(b)-K(a)|\le C_L(h/r)(1+a)^{-8}.
\]
Subtract the two integral formulas, first changing the vector and
then the kernel. Since \(h\le h/r\) and \(c_r\ge r^2/(4\pi^2)\) by \eqref{kernel-estimates},
these bounds give \eqref{eq:patchgrad}.
\end{proof}

\begin{proof}[Proof of Lemma~\ref{smooth}]
Take \(N\) large enough for Lemma~\ref{counts}. Fix \(t,P,R\) as in
Lemma~\ref{smooth} and put \(r=R/\sqrt N\). We compare the average of the samples
with the block means \(\overline U_B=\ell^{-2}\int_B U\).

\par\smallskip\noindent\textbf{Step 1. Estimate the effect of rounding the counts.}\enspace
For a side \(e\) let \(\overline U_e\) be the mean on \(e\) in its
free parameter. We have
\begin{equation}\label{blockmean}
 \int_B |U-\overline U_B|
 +\ell^2|\overline U_B-\overline U_e|\le C\ell\int_B A .
\end{equation}
Indeed, for \((x,y),(u,v)\in B\),
\[
 |U(x,y)-U(u,v)|\le
 \int_{x_0}^{x_0+\ell}|\partial_x U(s,y)|\dd s+
 \int_{y_0}^{y_0+\ell}|\partial_y U(u,s)|\dd s .
\]
Average in \((u,v)\) and integrate in \((x,y)\) to bound the first
term by \(\ell\int_B(|\partial_x U|+|\partial_y U|)\).
For a vertical side compare each point with the point at the same
height on \(e\). Integrating the first integral alone bounds the
second term by \(\ell\int_B|\partial_x U|\). For a horizontal side
use \(\partial_y U\). This proves \eqref{blockmean} by \eqref{eq:patchgrad}.

Consecutive blocks share a full side by Step~3 of
Algorithm~\ref{alg:patch}. Their side means agree since the parameter
is the same up to reversal. In \eqref{eq:prefix} take
\(a_B=\overline U_B\) and subtract this common mean from both
terms of each difference. Each block occurs at most twice and
\(0\le S_j-\lfloor S_j\rfloor<1\), so
\[
 \left|\sum_B\frac{n_B-T_B}N\overline U_B\right|
 \le\frac C{N\ell}\sum_B\int_B A\le C N^{-2/3}\|P\|.
\]

\par\smallskip\noindent\textbf{Step 2. Compute the contribution of the targets.}\enspace
On each patch set
\[
 \bm b=(b_1,b_2)^T
 =\big((\mu_1-\tfrac12)\rho(x,y),\,(\mu_2-\tfrac12)\rho(y,x)\big)^T.
\]
By \eqref{target} and \eqref{area},
\[
 \frac{T_B}N=\int_B\left(\frac{J}{4\pi}+
             \frac2{\sqrt N}(\partial_x b_1+\partial_y b_2)\right).
\]
The integrand differs from \(J(\bm c)/(4\pi)\) by \(O(\ell)\)
since the first derivatives of \(J,\bm b\) are bounded and
\(N^{-1/2}\le C\ell\). Multiplying by \(\overline U_B-U\) removes
that constant upon integration. By \eqref{blockmean} the remaining
integral is bounded by \(C\ell^2\int_B A\). Thus
\[
 \frac{T_B}N\overline U_B
 =\int_B\frac{JU}{4\pi}+\frac2{\sqrt N}\int_B U(\partial_x b_1+\partial_y b_2)
       +O\left(\ell^2\int_B A\right).
\]
Integrate \(\partial_x(Ub_1)+\partial_y(Ub_2)\) over all blocks.
The boundary terms cancel on each shared side inside a patch.
Across patches the values of \(U\) agree and the signed coefficients
cancel by Lemma~\ref{edge}. Thus the sum of these integrals is zero.
Expanding the derivatives and using Step~1 and \(\ell^2\le N^{-2/3}\)
gives
\begin{equation}\label{macro}
 \sum_B\frac{n_B}N\overline U_B
 =\av Q-\frac2{\sqrt N}\sum_B\int_B\ip{\bm b}{\grad_{\R^2} U}
       +O(N^{-2/3}\|P\|).
\end{equation}

\par\smallskip\noindent\textbf{Step 3. Compare each sample with a rectangle mean.}\enspace
For each layer separately, divide row \(h\) into \(q_h^\pm\)
rectangles of width \(\ell/q_h^\pm\) and height \(H_h\).
Let \(D\) be the rectangle of index \(m\) from the left, starting
at zero, \(\bm a\) its center and \(\bm p'=\bm p_{h,m}^\pm\)
its sample. By \eqref{row:lower} and \eqref{row:upper},
\[
 \bm p'-\bm a=\bm\delta^\pm
 =\begin{pmatrix}
 (\ell/q_h^\pm)(\mu_1(\bm c)-1/2\pm s_1)\\
 H_h(\mu_2(\bm c)-1/2\pm s_2)
 \end{pmatrix}.
\]
The diameter of \(D\) is at most \(C/\sqrt N\le Cr\) by
Lemma~\ref{counts}. For \(\bm p\in D\), integrate along the
segment to \(\bm p'\). By \eqref{eq:patchgrad} the derivative
changes by at most \(C A(\bm p)/R\), giving
\[
 U(\bm p')=U(\bm p)+\ip{\bm\delta^\pm+\bm a-\bm p}{\grad_{\R^2} U(\bm p)}
             +O\left(\frac{A(\bm p)}{R\sqrt N}\right).
\]
Since \(\int_D(\bm a-\bm p)\dd\bm p=\bm0\), we can replace
\(\grad_{\R^2} U(\bm p)\) by \(\grad_{\R^2} U(\bm p)-\grad_{\R^2} U(\bm a)\) in the integral of
the term with \(\bm a-\bm p\). The same derivative bound absorbs
this integral into the error. With \(|D|=\ell H_h/q_h^\pm\) this gives
\[
 \frac{U(\bm p')}N
 =\frac1{N|D|}\int_D(U+\ip{\bm\delta^\pm}{\grad_{\R^2} U})
   +O\left(\frac1{R\sqrt N}\int_D A\right),
\]
where \(16\le N|D|\le400\) by Lemma~\ref{counts}(iii).

\par\smallskip\noindent\textbf{Step 4. Add both layers and cancel the first-order terms.}\enspace
Each layer covers the same row once, even when the two counts
differ. By \eqref{height} the combined coefficient of \(U\) is
\((q_h^-+q_h^+)/(N\ell H_h)=n_B/(N\ell^2)\).
For each sign the coefficient paired with \(\grad_{\R^2} U\) is
\[
 \frac{q_h^\pm\bm\delta^\pm}{N\ell H_h}
 =\begin{pmatrix}
 (\mu_1(\bm c)-1/2\pm s_1)/(NH_h)\\
 q_h^\pm(\mu_2(\bm c)-1/2\pm s_2)/(N\ell)
 \end{pmatrix}.
\]
Divide \eqref{spacings} by \(N\). Throughout the row we have
\[
 \frac{1}{NH_h}=\frac{\rho(x,y)}{\sqrt N}+O(N^{-2/3}),\qquad
 \frac{q_h^\pm}{N\ell}=\frac{\rho(y,x)}{\sqrt N}+O(N^{-2/3}).
\]
Replacing
\(\bm\mu(\bm c)\) by \(\bm\mu(x,y)\) costs \(O(\ell/\sqrt N)\)
by \eqref{mu}. The two signs of \(\bm s\) therefore cancel in the
leading term, leaving \(2\bm b/\sqrt N+O(N^{-2/3})\).
In particular, unequal layer counts cost at most
\(|q_h^+-q_h^-|\,|s_2|/(N\ell)\le C N^{-2/3}\).
Sum over rows and blocks, using
\(\eu{\grad_{\R^2} U}\le CA\) and \(\sum_B\int_B A\le C\|P\|\) from
Lemma~\ref{cl:smoothgrad}. We obtain
\[
 \frac1N\sum_i Q(\bm x_i)
 =\sum_B\frac{n_B}N\overline U_B+\frac2{\sqrt N}\sum_B\int_B\ip{\bm b}{\grad_{\R^2} U}
 +O\left(\left(N^{-2/3}+\frac1{R\sqrt N}\right)\|P\|\right).
\]
Substitution of \eqref{macro} cancels the two derivative integrals.
Since \(N^{-2/3}=N^{-1/2}N^{-1/6}\), this proves \eqref{low}.
\end{proof}

\begin{thebibliography}{99}

\bibitem{ACSW2010}
C. An, X. Chen, I. H. Sloan and R. S. Womersley,
Well conditioned spherical designs for integration and interpolation on the two-sphere,
\emph{SIAM J. Numer. Anal.} \textbf{48} (2010), 2135--2157.

\bibitem{ACSW2012}
C. An, X. Chen, I. H. Sloan and R. S. Womersley,
Regularized least squares approximations on the sphere using spherical designs,
\emph{SIAM J. Numer. Anal.} \textbf{50} (2012), 1513--1534.

\bibitem{AX2020}
C. An and Y. Xiao,
Numerical construction of spherical \(t\)-designs by Barzilai--Borwein method,
\emph{Appl. Numer. Math.} \textbf{150} (2020), 295--302.

\bibitem{AZ2026}
C. An and X. Zhuang,
A survey on spherical designs: Existence, numerical constructions and applications,
\emph{J. Complexity} \textbf{98} (2026), Art.~102096.

\bibitem{ABPR26}
A. Arman, A. Bondarenko, A. Prymak and D. Radchenko,
A construction of spherical \(5\)-designs with \(O(d^2)\) points,
arXiv:2606.01376 (2026).

\bibitem{BRV2013}
A. Bondarenko, D. Radchenko and M. Viazovska,
Optimal asymptotic bounds for spherical designs,
\emph{Ann. of Math. (2)} \textbf{178} (2013), 443--452.

\bibitem{BRV2015}
A. Bondarenko, D. Radchenko and M. Viazovska,
Well-separated spherical designs,
\emph{Constr. Approx.} \textbf{41} (2015), 93--112.

\bibitem{BondarenkoViazovska2010}
A. V. Bondarenko and M. S. Viazovska,
Spherical designs via Brouwer fixed point theorem,
\emph{SIAM J. Discrete Math.} \textbf{24} (2010), 207--217.

\bibitem{ChenFrommerLang2011}
X. Chen, A. Frommer and B. Lang,
Computational existence proofs for spherical \(t\)-designs,
\emph{Numer. Math.} \textbf{117} (2011), 289--305.

\bibitem{ChenWomersley2006}
X. Chen and R. S. Womersley,
Existence of solutions to systems of underdetermined equations and spherical designs,
\emph{SIAM J. Numer. Anal.} \textbf{44} (2006), 2326--2341.

\bibitem{CohnElkies2003}
H. Cohn and N. Elkies,
New upper bounds on sphere packings I,
\emph{Ann. of Math. (2)} \textbf{157} (2003), 689--714.

\bibitem{DGS1977}
P. Delsarte, J. M. Goethals and J. J. Seidel,
Spherical codes and designs,
\emph{Geom. Dedicata} \textbf{6} (1977), 363--388.

\bibitem{Gorbachev2014}
D. V. Gorbachev,
Lower asymptotic bounds for cardinality of designs on the sphere
\(S^2\) and the ball \(B^2\),
\emph{Izv. Tula State Univ. Nat. Sci.} (2014), no.~4, 11--25 (in Russian).

\bibitem{HardinSloane1996}
R. H. Hardin and N. J. A. Sloane,
McLaren's improved snub cube and other new spherical designs in three dimensions,
\emph{Discrete Comput. Geom.} \textbf{15} (1996), 429--441.

\bibitem{JZ2026}
A. R. Jatoi and X. Zhuang,
Nested spherical designs of optimal order,
arXiv:2611.33856 (2026).


\bibitem{Johnsen2011}
J. Johnsen,
Pointwise estimates of pseudo-differential operators,
\emph{J. Pseudo-Differ. Oper. Appl.} \textbf{2} (2011), 377--398.
arXiv:1609.07331.

\bibitem{KorevaarMeyers1993}
J. Korevaar and J. L. H. Meyers,
Spherical Faraday cage for the case of equal point charges and
Chebyshev-type quadrature on the sphere,
\emph{Integral Transforms Spec. Funct.} \textbf{1} (1993), 105--117.

\bibitem{MarzoPridhnani2014}
J. Marzo and B. Pridhnani,
Sufficient conditions for sampling and interpolation on the sphere,
\emph{Constr. Approx.} \textbf{40} (2014), 241--257.
arXiv:1302.6730.

\bibitem{SeymourZaslavsky1984}
P. D. Seymour and T. Zaslavsky,
Averaging sets: a generalization of mean values and spherical designs,
\emph{Adv. Math.} \textbf{52} (1984), 213--240.

\bibitem{VTO2022}
V. Vuojamo, V. Turunen and H. Orelma,
Time--frequency analysis in \(\R^n\),
\emph{J. Fourier Anal. Appl.} \textbf{28} (2022), Art.~6.

\bibitem{XZ2023}
Y. Xiao and X. Zhuang,
Spherical framelets from spherical designs,
\emph{SIAM J. Imaging Sci.} \textbf{16} (2023), no.~4, 2072--2104.

\bibitem{XZ2025}
Y. Xiao and X. Zhuang,
Spherical designs for function approximation and beyond,
\emph{Sampl. Theory Signal Process. Data Anal.} \textbf{23} (2025), Art.~9.

\bibitem{XZ2026}
Y. Xiao and X. Zhuang,
Uniformly well-separated nested spherical designs,
arXiv:2612.15877 (2026).

\bibitem{XuXu2026}
Z. Xu and Z. Xu,
Spherical \(t\)-designs on \(\Sph\) with \(54t^2\) points,
arXiv:2609.15016 (2026).

\bibitem{Yudin1997}
V. A. Yudin,
Lower bounds for spherical designs,
\emph{Izv. Math.} \textbf{61} (1997), no.~3, 673--683.

\bibitem{ZZ2024}
R. Zheng and X. Zhuang,
On the existence and estimates of nested spherical designs,
\emph{Appl. Comput. Harmon. Anal.} \textbf{73} (2024), Art.~101672.

\end{thebibliography}
\end{document}